\documentclass[reqno,a4paper,11pt]{amsart}
\usepackage{hyperref}
\usepackage{tikz}
\usetikzlibrary{arrows.meta,calc,decorations.pathreplacing}
\usepackage[active]{srcltx}
\usepackage[curve]{xypic}
\usepackage{graphicx}
\usepackage{mathrsfs}
\usepackage{geometry}
\usepackage{color}

\colorlet{BLUE}{blue}

\usepackage[active]{srcltx}
\usepackage{epsfig,amsmath}
\usepackage[english]{babel}
\usepackage{amsmath,amsfonts,amssymb,amscd,color,epsfig,amsthm}
\providecommand{\th}{Theorem}

\newcommand{\Hd}{\operatorname{dim}_{\!H}}
\newcommand{\Crit}{\operatorname{Crit}}

\newtheorem{theorem}{Theorem}[section]
\newtheorem{lemma}[theorem]{Lemma}
\newtheorem{proposition}[theorem]{Proposition}
\newtheorem{corollary}[theorem]{Corollary}

\theoremstyle{remark}

\theoremstyle{plain}

\numberwithin{equation}{section}

\newcommand{\wh}{\widehat}

\def\EEE{{\cal E}}

\def\LLL{{\cal L}}

\def\VVV{{\cal V}}

\def\G{\Gamma}

\def\R{\mbox{$\mathbb R$}}
\def\H{\mbox{$\mathbb H$}}
\def\C{\mbox{$\mathbb C$}}

\def\D{\mathbb D}

\def\R{\mathbb R}

\def\lv{ \left(\begin{matrix} }
 \def\rv{\end{matrix}\right)}

\def\cal{\mathcal}

\def\dw{{\dw}}

\def\Bla{Blaschke product }

\usepackage{tikz}
\usetikzlibrary{arrows}
\tikzstyle{every picture}=[> = to]
\tikzset{cdlabel/.style={execute at begin node=$\scriptstyle,execute at end node=$}}
\tikzset{implication/.style={double equal sign distance, -implies}}
\tikzset{biimplication/.style={double equal sign distance, implies-implies}}

\def\dw{{\ \mathrm{d}w}}
\newcommand{\PaperNeedspace}[1]{\par\begingroup
  \dimen0=#1\relax\advance\dimen0 by\pagetotal
  \ifdim\dimen0>\pagegoal\newpage\fi\endgroup}
\hypersetup{hidelinks,pdftitle={Continuity of biaccessible dimension for polynomials}}

\newcommand{\Disk}{\mathbb D}
\newcommand{\Halfplane}{\mathbb H}
\newcommand{\Real}{\mathbb R}

\newcommand{\dimH}{\operatorname{dim}_{\mathrm H}}
\newcommand{\hypdim}{\operatorname{dim}_{\mathrm{hyp}}}

\hypersetup{hidelinks,pdftitle={Hyperbolic dimension and rigidity of connected Julia sets},pdfsubject={Parabolic basin rigidity, Fatou orbit pairs, and geometric pressure}}
\title{Dimension dichotomy of connected Julia sets}
\author{Yan Gao}
\address{Yan Gao, School of Mathematical Sciences, Shenzhen University, Shenzhen 518061, China}
\email{gyan@szu.edu.cn}
\author{Lele Xu}
\address{Lele Xu, School of Mathematical Sciences, Shenzhen University, Shenzhen 518061, China}
\email{2450191001@mails.szu.edu.cn}

\date{}

\begin{document}
\begin{abstract}
We prove that if the Julia set $J(f)$ of a rational map $f$ is connected,  then either $\dimH J(f)>1$, or a
M\"obius transformation sends $J(f)$ onto a circle or a closed
line segment. This  resolves the dimension-dichotomy conjecture of Przytycki and Zdunik, as well as a related question raised by Bishop.
\end{abstract}
\maketitle

\section{Introduction}\label{sec:introduction}

Let $f:\overline{\mathbb C}\to\overline{\mathbb C}$ be a rational map of degree at least $2$.
If its Julia set $J(f)$ is connected, the Hausdorff dimension $\dimH J(f)$ is
at least one. Our main result establishes geometric rigidity in the case of equality.

\begin{theorem}\label{thm:main1}
If $J(f)$ is connected, then either $\dimH J(f)>1$, or a
M\"obius transformation carries $J(f)$ onto a circle or a closed
line segment.
\end{theorem}

This theorem resolves the dimension-dichotomy conjecture of Przytycki-Zdunik \cite[Conjecture~12]{PrzytyckiZdunik2021}, and also answers a question of Bishop \cite[p.~207]{Bishop2001}: whether a connected rational
Julia set of Hausdorff dimension one must be analytic.

For polynomials with connected Julia set, the result follows
from Zdunik's work \cite{Zd}.
Recently, Przytycki and Zdunik extended it to
polynomial Julia sets that are not totally disconnected \cite{PrzytyckiZdunik2021}.
Hamilton proved the dimension dichotomy for rational maps
whose Julia set is a Jordan curve \cite[Theorem~1]{Hamilton}.
Das, Simmons and Urba\'nski obtained a dimension rigidity theorem
under a measure-theoretic hypothesis on the part of the Julia set
outside the radial Julia set \cite[Theorem~2.3]{DSU2017}.

\vspace{2pt}

Theorem \ref{thm:main1} follows directly from the ensuing hyperbolic-dimension dichotomy.\vspace{2pt}

A \emph{hyperbolic set} of $f$ is a compact $f$-invariant subset of $J(f)$
on which $f$ is uniformly expanding in the spherical metric. For a
compact $f$-invariant set $K$, its \emph{hyperbolic dimension}
$\hypdim(K;f)$ is the supremum of the Hausdorff dimensions of hyperbolic 
sets  of $f$ within $K$. In particular,
$\hypdim(K;f)\le\dimH K$.

\begin{theorem}\label{thm:main}
If $J(f)$ is connected and not equal to $\overline{\C}$, then either $\hypdim J(f)>1$, or a
M\"obius transformation sends $J(f)$ onto a circle or a closed segment.
\end{theorem}

If \(f\) has a simply connected attracting Fatou component, Przytycki established the following local hyperbolic-dimension dichotomy  \cite[Theorem~A]{Przytycki2006}.\vspace{8pt}

\noindent {\bf Theorem A} (\cite{Przytycki2006}).
\emph{If $U$ is a simply connected $f$-invariant attracting
Fatou component, then either
$\hypdim(\partial U;f)>1$, or $\partial U=J(f)$ and a
M\"obius transformation sends this set onto a circle or a closed
line segment.}\vspace{8pt}

Therefore, it
remains to consider the cases where $f$ has a simply connected
parabolic domain or a Siegel disk.

\begin{theorem}\label{thm:rotation-dimension}
If $f$ has a Siegel disk or a Herman ring, then $\hypdim J(f)>1$.
\end{theorem}

Graczyk and Jones estimated the boundary dimension of quasiconformal Siegel disks with a boundary critical point \cite{GraczykJones2002}, whereas Theorem~\ref{thm:rotation-dimension} concerns the entire Julia set and requires no boundary regularity or arithmetic assumptions.

\begin{theorem}\label{thm:parabolic}
If $U$ is a simply connected $f$-invariant parabolic Fatou component, then either $\hypdim(\partial U;f)>1$, or
$\partial U=J(f)$ and a M\"obius transformation carries this set onto
a circle or a closed line segment.
\end{theorem}

For a parabolic basin with Jordan curve boundary, Urba\'nski showed that if the closure of the critical orbits meets the boundary only at the parabolic point, then the boundary is either a generalized circle or has Hausdorff dimension greater than one  \cite[Theorem~6.3 and Corollary~6.4]{Urbanski1991}.
For transcendental entire maps in the Eremenko--Lyubich class, Bara\'nski et al.\ proved that parabolic basin boundaries have hyperbolic dimension greater than one under additional hypotheses on the degree and singular values \cite[Theorem~B]{BKMPZ2025}.


\begin{proof}[Deduction of Theorem~\ref{thm:main}]
Since $J(f)$ is connected, every Fatou component is simply
connected. Suppose that $J(f)\ne\overline{\mathbb C}$ and
$\hypdim J(f)\le1$. By Sullivan's no-wandering-domains theorem \cite{Sullivan1985}, there is a periodic Fatou component $U$ of period $p\geq1$. By Theorem
\ref{thm:rotation-dimension}, $U$ is attracting or parabolic. Since
\[
 \hypdim(\partial U;f^p)
 \le\hypdim(J(f);f^p)=\hypdim(J(f);f)\le1,
\]
where the equality follows from Lemma~\ref{pre:iterate},
we apply Theorem~A or Theorem~\ref{thm:parabolic} to $(f^p,U)$, which completes the proof.
\end{proof}

\subsection{Ideas of the proofs}

The two proofs share the same basic idea:  constructing suitable
systems of inverse branches of iterates of $f$.
For Theorem~\ref{thm:rotation-dimension}, we establish an orbit-pair
criterion: two uniformly separated orbits contained in a compact
subset of the Fatou set, together with a critical point in the Julia
set, yield a finite conformal iterated function system  whose
limit set has dimension $>1$. For Theorem~\ref{thm:parabolic}, we
construct compatible return systems with countably many inverse branches to prove rigidity under the
hypothesis $\hypdim(\partial U;f)\le1$.
\vspace{5pt}

\noindent\emph{Outline of the proof for Theorem \ref{thm:rotation-dimension}}.
By the equality of tree and hyperbolic pressures \cite[Theorem~A]{PRLS2004} and Bowen's formula (see Section \ref{sec:global-pressure}), obtaining a hyperbolic set of dimension larger than \(1\) reduces to finding, in a suitable M\"obius coordinate, constants \(C>0\) and \(\rho>1\) such that
\begin{equation}\label{eq:13}
 \mathcal L_1^n\mathbf{1}(z)\ge C\rho^n,
 \quad \forall\, n\ge1,\ z\in J(f)\setminus P(f),
\end{equation}
where \(\mathcal L_1v(z)=\sum_{f(w)=z}v(w)/|f'(w)|\), and
\(P(f)=\bigcup_{n\ge1}f^n(\Crit(f))\) is the forward orbit of the critical set, without taking its closure.

To achieve \eqref{eq:13}, we first construct positive functions \(u_n\) uniformly comparable to \(\mathbf{1}\) on \(J(f)\) with \(\mathcal L_1u_n\ge u_{n+1}\). The definition of \(\mathcal L_1\) suggests taking absolute values of the push-forward of a meromorphic one-form.
We then choose a   meromorphic one-form with two simple poles
\[
 \omega_{a,b}=\left(\frac{1}{z-a}-\frac{1}{z-b}\right)\,dz,
\]
where \(a,b\) lie on distinct concentric invariant circles in the rotation coordinate of a periodic Siegel disk or Herman ring. Since \(f_*\omega_{a,b}=\omega_{f(a),f(b)}\), tracking the orbits of \(a\) and \(b\) leads to the definition \(u_n(z)=|\omega_{f^n(a),f^n(b)}(z)|\) on \(J(f)\). This \(u_n\) is uniformly comparable to \(\mathbf{1}\), and the triangle inequality gives \(\mathcal L_1u_n\ge u_{n+1}\).

Near a critical value in \(J(f)\), the large inverse derivative makes this inequality uniformly strict. Topological exactness turns this local strictness into a uniform multiplicative gain after finitely many iterates, thus yielding \eqref{eq:13}.
\vspace{3pt}

\noindent\emph{Outline of the proof for Theorem \ref{thm:parabolic}}.
If $U$ is an attracting domain, the boundary model is uniformly
expanding and has an invariant probability measure.
Przytycki uses a central limit theorem to compare the logarithmic
derivatives in the two planes: positive variance gives dimension $>1$,
while zero variance leads to analytic rigidity
\cite{PUZ1989,Przytycki2006}. In the parabolic case, however, the parabolic fixed
point destroys uniform expansion, and the natural invariant measure  is infinite.

In an unpublished note \cite{Przytycki1995notes}, the authors pursued the attracting-basin approach by passing to the first-return map away from the parabolic point. They sketched a proof of analytic rigidity under the condition that the logarithmic derivatives of the two return maps differ by an integrable coboundary. In the complementary case, they proposed applying a central limit theorem to obtain dimension growth, but left the required fluctuation estimates open. By contrast, our approach takes the bound \(\hypdim(\partial U;f)\le 1\) as a starting point and uses it to derive rigidity from the normalized Jacobians of corresponding inverse branches.

Let $h:\mathbb H\to U$ be a Riemann map and 
$B=h^{-1}\circ f\circ h$. We call $w\in\mathbb H$  the model
coordinate and $z=h(w)\in U$ the original coordinate. By Brolin's continuation
argument 
\cite{Brolin1965}, it suffices to extend $h$ holomorphically
across one real interval. We adapt the rigidity argument of
Mauldin--Przytycki--Urba\'nski \cite[Section~4]{MPU2001}, who start with a
topological conjugacy of limit sets that preserves the class of conformal
measures; while our boundary map \(h^*\) is initially only measurable and may
identify distinct accesses.

We first construct matched inverse return branches in both coordinates, such that the model branches partition a set \(E\subset\mathbb R\) of positive length modulo null sets.
The bound \(\hypdim(\partial U;f)\le1\) controls the sums of inverse derivative moduli in the original coordinate. Together with the equality of the integrals of the two return logarithmic derivatives, we obtain that the normalized inverse-branch Jacobians  agree under \(h^*\) almost everywhere on \(E\).
Finally, these real-analytic Jacobian identities, combined with inverse-branch rescaling and Ji--Xie's rigidity theorem \cite{JiXie2023}, allow us to extend \(h\) holomorphically across a real interval.

To prove the equality of the integrals of the two return logarithmic derivatives, we first show that
$\log B'$ and $\log|f'\circ h^*|$ belong to $L^1(dx)$ and have the
same positive integral. By controlling the logarithmic derivatives accumulated during returns, we then transfer this identity to the return system.
\vspace{5pt}

The paper is organized as follows. Section~\ref{sec:preliminaries} presents preliminary results. Section~\ref{sec:orbit-pair} proves the orbit-pair criterion and Theorem~\ref{thm:rotation-dimension}. Sections~\ref{sec:measure}--\ref{sec:global} are devoted to the proof of Theorem~\ref{thm:parabolic}: Section~4 establishes the integrability and equality of the integrals for \(\log B'\) and \(\log|f'\circ h^*|\); Section~5 constructs the compatible return inverse-branches; Section~6 proves the local analytic extension; and Section~7 derives the rational extension from it. Appendix~\ref{app:radius} provides a direct common-radius argument for rational maps, and Appendix~\ref{sec:11} gives the proof of Lemma~\ref{rig:all-circle}.
\vspace{8pt}

\noindent{\bf Acknowledgement.} The first author is supported by the National Key R\&D Program of China Grant No.\,2021YFA1003203 and 
the NSFC Grant Nos. 12322104, 12671097.

\vspace{10pt}

\noindent{\bf Declaration on the use of AI.} ChatGPT (GPT-6 Astra) was used for exploratory discussions regarding the content of this manuscript, and for assisting with language editing and searching for references. The final results and text were written by the authors, who take full responsibility for the content of the paper.

\section{Preliminaries}\label{sec:preliminaries}

\subsection{Dynamics of rational maps}

We use the spherical (chordal) distance
\[
 \chi(z,w)=\frac{|z-w|}{\sqrt{1+|z|^2}\sqrt{1+|w|^2}},
 \qquad \chi(z,\infty)=\frac1{\sqrt{1+|z|^2}},
\]
and write $D_\#(z,r)=\{w:\chi(z,w)<r\}$. It is uniformly
comparable to spherical geodesic distance. We denote $\D=\{z\in\C:|z|<1\}$ and $\mathbb S=\partial \D$.

For a rational map $f$
of degree at least two, we define
\[
 P(f)=\bigcup_{j\ge1}\{f^j(c):c\text{ is a critical point of }f\},
\]
without taking the closure. Its spherical derivative is
\[
 f^\#(z)=\lim_{w\to z}\frac{\chi(f(w),f(z))}{\chi(w,z)}
 =|f'(z)|\frac{1+|z|^2}{1+|f(z)|^2}
\]
when $z,f(z)$ are finite. The limit defines it in every coordinate.

\begin{lemma}\label{pre:iterate}
If $f(K)=K$ for a compact set $K$, then
$\hypdim(K;f^k)=\hypdim(K;f)$ for every $k\ge1$.
\end{lemma}
\begin{proof}
Any $f$-invariant expanding set is expanding for $f^k$. Conversely,
if $X\subset K$ is invariant and expanding for $f^k$, then $Y=\bigcup_{j=0}^{k-1}f^j(X)$ is $f$-invariant.
Since $X$ contains no critical points of $f^k$, compactness and
the chain rule transfer the expansion of $f^k|X$ to $f|_Y$, and
$\dimH Y\ge\dimH X$.
\end{proof}

We recall two inverse-branch tools from
\cite[Lemmas~9 and~11]{Dobbs2009}.
\begin{lemma}[Shrinking lemma]\label{pre:shrinking}
If $z\in J(f)$ and $W$ is a disk containing $z$, the spherical
derivatives of all univalent $f^n$-inverse branches on $W$ tend
locally uniformly to zero as $n\to\infty$.
\end{lemma}

\begin{lemma}[Nice neighborhoods]\label{pre:nice}
Let $z\in J(f)$ be nonperiodic, and let $W$ be a disk containing $z$. Fix $\lambda>1$. For every sufficiently small $r>0$, there is a
simply connected neighborhood $V$ of $z$ such that
\[
 D_\#(z,r)\subset V\subset D_\#(z,\lambda r)\Subset W\quad\text{and}
 \quad g(V)\cap V\ne\varnothing\ \Longrightarrow\ g(V)\subset V
\]
for every univalent iterated inverse branch $g$ of $f$ on $W$.
\end{lemma}

Following \cite[Definition~7.1]{JiXie2023}, a compact set \(K\) is called a \emph{conformal expanding repeller} for an iterate \(F=f^m\), if  $K$ is $F$-invariant and \emph{locally maximal} and \(F|_K\) is uniformly expanding and \emph{topologically exact}. Here local
maximality means $K=\bigcap_{n\ge0}F^{-n}(V)$ for a neighborhood
$V$ of $K$; exactness means every nonempty relatively open
subset of $K$ maps onto $K$ under some iterate. $K$ is \emph{linear}
if
\[
 \log F^\#=u\circ F-u+\psi\quad\text{on }K,
\]
where $u$ is continuous and $\psi$ is locally constant.
Equivalently, it admits a holomorphic affine atlas
\cite[Definition~7.5]{JiXie2023}.

\begin{theorem}[\cite{JiXie2023}, Theorem~1.1]\label{pre:linear-rigidity}
A rational map with an infinite linear conformal expanding repeller
is a Latt\`es map or a map of monomial type.
\end{theorem}
Here a map is of \emph{monomial type} if there exist an integer $|n|\geq2$ and a rational map $\pi$ such that  $f\circ\pi=\pi\circ(z\mapsto z^n)$.
Note that neither a Latt\`es map nor a monomial-type map has a parabolic periodic point.

We will use the following form of the Leau--Fatou theorem
\cite[Section~10]{Milnor2006}. Consider a holomorphic germ near $0$:
\begin{equation*}
 g(z)=z+a_{q+1}z^{q+1}+O(z^{q+2}),\qquad a_{q+1}\ne0,\quad q\ge1.
\end{equation*}

\begin{theorem}\label{pre:fatou}
There are $q$  attracting petals $D_k$ and univalent Fatou
coordinates $\varphi_k:D_k\to\mathbb C$, $k=1,\ldots,q$, with the following properties.
\begin{enumerate}
\item Distinct petals have disjoint closures except at $0$.
\item $\overline{g(D_k)}\subset D_k\cup\{0\}$ and $g^n\to0$ uniformly on $D_k$.
\item Every orbit tending to $0$  eventually enters a petal.
\item The petals may be chosen so that
$\varphi_k(D_k)=\{\operatorname{Re}\zeta>R_k\}$ and
$\varphi_k\circ g=\varphi_k+1$ on $D_k$. For a real-symmetric germ
and a real-symmetric petal, the coordinate is also
real-symmetric. The inverse $\psi_k=\varphi_k^{-1}$ satisfies
\begin{equation}\label{pre:fatou-asymptotics}
 \psi_k(\zeta)=C_k\zeta^{-1/q}(1+o(1)),\qquad
 \psi_k'(\zeta)=O(|\zeta|^{-1-1/q}),
\end{equation}
uniformly on translated compact subsets of a right half-plane.
In particular, $|g^n(z)|\asymp n^{-1/q}$ locally uniformly on $D_k$.
\end{enumerate}
\end{theorem}


\subsection{Complex-analytic tools}

\begin{lemma}[Koebe distortion]\label{pre:koebe}
Let \(D_0\Subset D\) be two disks. For any univalent map on \(D\), its derivative moduli at any two points of \(D_0\) are uniformly comparable, with the comparison constant depending only on the disks.
\end{lemma}
See, for example, \cite[Theorem~2.9]{McMullen1994}.
\begin{theorem}[Hardy estimate]\label{pre:hardy}
For a univalent map $S:\Disk\to\mathbb C$, the nontangential
boundary value $S^*$ exists and is finite almost everywhere. For
$0<\eta<1/2$,
\begin{equation}\label{eq:2}
 \int_{\mathbb S}|S^*-S(0)|^\eta\,\frac{|d\zeta|}{2\pi}
 \le C_\eta|S'(0)|^\eta.
\end{equation}
As a corollary, if $c\notin S(\Disk)$, then 
\begin{equation}\label{eq:3}
 \int_{\mathbb S}\left|\log\left|\frac{S^*-c}{S(0)-c}\right|\right|
 \,\frac{|d\zeta|}{2\pi}
 \le C_\eta'\left|\frac{S'(0)}{S(0)-c}\right|^\eta.
\end{equation}
The constants depend only on $\eta$.
\end{theorem}
\begin{proof}
For  the normalized univalent-function $S_0=(S-S(0))/S'(0)$, it follows from 
\cite[Part~III,  Theorem~4]{Hayman1959} that
\begin{equation}\label{eq:hardy-interior}
 \sup_{0<r<1}\int_{\mathbb S}|S_0(r\zeta)|^\eta
 \,\frac{|d\zeta|}{2\pi}\le C_\eta.
\end{equation}
The Hardy boundary theorem \cite[Theorem~2.2]{Duren1970} and Fatou's
lemma give the boundary values and \eqref{eq:2}. For
$v=(S-c)/(S(0)-c)=1+\varepsilon S_0$, with
$\varepsilon=S'(0)/(S(0)-c)$, the harmonic function $\log|v|$ has
mean zero on every centered circle. Hence
\[
 \int_{\mathbb S}|\log|v(r\zeta)||\,\frac{|d\zeta|}{2\pi}
 =2\int_{\mathbb S}\log^+|v(r\zeta)|\,\frac{|d\zeta|}{2\pi}
 \le C_\eta'|\varepsilon|^\eta,
\]
using $\log^+|1+w|\le C_\eta''|w|^\eta$ and
\eqref{eq:hardy-interior}. Then \eqref{eq:3} follows from Fatou Lemma.
\end{proof}

\begin{corollary}\label{cor:Hardy}
Let $I$ lie strictly inside the bottom edge of a rectangle $\Omega$,
and fix $a\in\Omega$. If $R:\Omega\to\mathbb C$ is univalent and
$0<\eta<1/2$, then
\begin{align*}
 \int_I|R^*(x)-R(a)|^\eta\,dx&\le C|R'(a)|^\eta,\\
 \int_I\left|\log\left|\frac{R^*(x)-c}{R(a)-c}\right|\right|\,dx
 &\le C\left|\frac{R'(a)}{R(a)-c}\right|^\eta
\end{align*}
for $c\notin R(\Omega)$, with $C$ depending only on
$\Omega,I,a,\eta$.
\end{corollary}
\begin{proof}
A fixed Riemann map $\phi:\Disk\to\Omega$, with $\phi(0)=a$,
extends across $\phi^{-1}(I)$ with derivative bounded above and away
from zero. By applying \eqref{eq:2}--\eqref{eq:3} to $R\circ\phi$ and
change variables on this arc, we obtain the estimate.
\end{proof}

\begin{lemma}\label{pre:local-log}
Let $h:\Halfplane\to\mathbb C$ be a univalent function. Then
$\log\chi(h^*(x),c)$ belongs to $L^1(I)$ for every bounded real
interval $I$ and every $c\in\overline{\mathbb C}$. 
\end{lemma}
\begin{proof}
For $c\in\C$, {choose an upper rectangle whose bottom edge
contains $I$ strictly in its interior and which is sufficiently thin to avoid
the (at most one) preimage of $c$.} By Corollary~\ref{cor:Hardy}, we obtain 
$\log|h^*-c|\in L^1(I)$ and $\log(1+|h^*|^2)\in L^1(I)$.
Then the assertion follows from chordal formula, including $c=\infty$.
\end{proof}

For $x\in\R$ such that $h^*(x)$ is defined and finite, its \emph{angular derivative} is
\[
 h'(x)=\angle\lim_{z\to x}\frac{h(z)-h^*(x)}{z-x},
\]
when this limit exists and is finite.
\begin{lemma}\label{pre:rectifiable}
Let $h:\Halfplane\to U$ be a conformal map and $E\subset\mathbb R$
measurable. If $h^*(x)$ belongs to a countable union of rectifiable
curves for almost every $x\in E$, then $h$ has a finite nonzero
angular derivative almost everywhere on $E$.
\end{lemma}
\begin{proof}
Let $\omega$ denote harmonic measure on $\partial U$ based at
$h(i)$, and $\Gamma$  the  countable union of
rectifiable curves. Then $\omega$ is the pushforward of
$dx/(\pi(1+x^2))$ by $h^*$.

By \cite[Theorem~1]{McMillan1969}, for Lebesgue-almost every
$x\in\mathbb R$, either $h$ has a finite nonzero angular
derivative at $x$, or $x$ represents a twist access.
Following \cite[p.~512]{BishopJones1990},
there is a set $A\subset\partial U$ with $\mathcal H^1(A)=0$
such that $h^*(x)\in A$ for Lebesgue-almost every parameter $x$
representing a twist access.

Since $\omega$ is absolutely continuous with respect to $\mathcal H^1$ on each rectifiable
curve \cite[Theorem~1]{BishopJones1990},   we obtain $\omega(A\cap\Gamma)=0$. It then follows that
 $(h^*)^{-1}(A\cap\Gamma)$ has Lebesgue measure zero.
By hypothesis, almost every twist access with parameter in $E$
lands in $A\cap\Gamma$. Thus the twist alternative occurs only
on a null subset of $E$, proving the assertion.
\end{proof}

A zero-free holomorphic function $G$ on $\Disk$ is \emph{outer}
if $\log|G^*|\in L^1(\partial\Disk)$ and $\log|G|$ is the Poisson
integral of $\log|G^*|$.
\begin{lemma}\label{pre:outer}
If $v:\Disk\to\mathbb C$ is univalent, then $v-c$ is outer when
$c\notin v(\Disk)$, and $(v-c)/b_\alpha$ is outer when
$c=v(\alpha)$, where $b_\alpha(z)=(z-\alpha)/(1-\bar\alpha z)$.
Consequently, a finite product or quotient of functions $Q\circ v$,
with $Q$ nonzero rational and $v$ univalent, is outer whenever it
extends holomorphically and without zeros to $\Disk$.
\end{lemma}
\begin{proof}
The first assertions follow from \cite[Theorem~3.17]{Duren1970}.
For the consequence, factor the rational functions into linear
factors. The Blaschke factors cancel, and the corresponding
Poisson representations can be added or subtracted.
\end{proof}

\begin{lemma}\label{pre:zero-sets}
The zero set of a nonzero real-analytic function on a connected
plane domain is covered by countably many rectifiable analytic
arcs and countably many points.
\end{lemma}
This follows from local plane-curve theory; see
\cite[Theorem 6.3.3\,(2)]{KrantzParks2002}.

\subsection{Transfer operator and natural extension}\label{pre:ergodic}

Let $X$ be a Borel subset of a compact metric space, with its Borel
$\sigma$-algebra and a $\sigma$-finite measure $\mu$. For a finite
or countable family $\Phi=(\phi_i)$ of measurable self-maps and
nonnegative measurable weights $J_i$, define the transfer operator $\LLL_{\Phi,J}$ by
\begin{equation}\label{pre:weighted-transfer}
 (\mathcal L_{\Phi,J}v)(x)=\sum_iJ_i(x)v(\phi_i(x))
\end{equation}
for nonnegative measurable $v$, allowing the value $+\infty$. If $\Phi$ is a holomorphic family, write simply
$\mathcal L_{\Phi,t}=\mathcal L_{\Phi,(|\phi_i'|^t)}$ and
$\mathcal L_\Phi=\mathcal L_{\Phi,1}$. The chain rule gives
\begin{equation}\label{pre:branch-iterate}
 \mathcal L_\Phi^n\mathbf1(z)=\sum_{|w|=n}|\phi_w'(z)|,
 \qquad \phi_w=\phi_{i_n}\circ\cdots\circ\phi_{i_1}.
\end{equation}

The following is a Ces\`aro argument with analytic compactness;
compare \cite[Lemma~12]{Dobbs2009} and \cite[Lemma~35]{Dobbs2012}.
\begin{lemma}\label{pre:density}
Let $D_0\Subset D$ be disks and $\phi_i:D\to D_0$ a finite or
countable family of univalent maps. If, at one point $z_0\in D$,
\begin{equation}\label{eq:6}
 0<c\le\mathcal L_\Phi^n\mathbf1(z_0)\le C<\infty,
 \quad\forall\, n\ge0,
\end{equation}
then $\mathcal L_\Phi$ has a strictly positive real-analytic fixed
function on $D$.
\end{lemma}

\begin{proof}
Set $u_n=\mathcal L_\Phi^n\mathbf{1}$ and
$H_N=N^{-1}\sum_{n=0}^{N-1}u_n$. By Koebe distortion, 
for every compact set $L\subset D$ there is a constant $C_L\ge1$
such that, for every $z\in L$ and every word $w$,
\begin{equation}\label{eq:7}
 C_L^{-1}|\phi_w'(z_0)|\le|\phi_w'(z)|
 \le C_L|\phi_w'(z_0)|.
\end{equation}
 Summing over words gives
$
c/C_L\le u_n,H_N\le C_LC
$ on $L$.

To obtain a real-analytic limit, choose holomorphic square roots
$q_w^2=\phi_w'$ and define, on $D\times D^*$ with
$D^*=\{\bar z:z\in D\}$,
\[
 \widetilde u_n(z,\zeta)
 =\sum_{|w|=n}q_w(z)\overline{q_w(\bar\zeta)},
 \qquad \widetilde u_0=1.
\]
By \eqref{eq:6} and \eqref{eq:7}, these series converge locally
uniformly, and their Ces\`aro averages form a normal family.
A locally uniform subsequential limit $\widetilde H$ is
holomorphic with respect to both $z$ and $\zeta$. Since $\widetilde u_n(z,\bar z)=u_n(z)$, the function
$
 H(z)=\widetilde H(z,\bar z)
$
is real analytic and is the corresponding locally uniform limit
of $H_N$. The lower bound above also implies $H>0$.
By \eqref{eq:6} and \eqref{eq:7},
\[
 \sum_i\sup_L|\phi_i'|
 \le C_L\sum_i|\phi_i'(z_0)|<\infty.
\]
Since $\phi_i(L)\subset\overline{D_0}\Subset D$ for every $i$,
the same subsequence satisfies
$\mathcal L_\Phi H_N\to\mathcal L_\Phi H$ uniformly on $L$. Finally, $\mathcal L_\Phi H_N-H_N=(u_N-1)/N\to0$, so $\mathcal L_\Phi H=H$.
\end{proof}

A measurable map $T:X\to X$ \emph{preserves} $\mu$ if
$\mu (T^{-1}(E))=\mu(E)$ for every measurable $E$. It is
\emph{conservative} if almost every point of every measurable set
returns to that set infinitely often, and \emph{ergodic} if every
invariant measurable set is null or conull.
Its \emph{backward-orbit space} and \emph{invertible shift} are
\[
 \begin{gathered}
 \widehat X=\{\wh{x}=(x_0,x_{-1},\ldots):T(x_{-j})=x_{-j+1},j\geq1\},\\
 \widehat T(x_0,x_{-1},\ldots)=(T(x_0),x_0,x_{-1},\ldots).
 \end{gathered}
\]
Equip $\widehat X$ with the coordinate $\sigma$-algebra and write
$\pi(\widehat x)=x_0$. If $T$ preserves $\mu$, there is a unique
$\sigma$-finite invariant measure $\widehat\mu$ determined by
\[
 \widehat\mu\{\wh{x}:x_{-j}\in E_j\text{ for }0\le j\le n\}
 =\mu\left(\bigcap_{j=0}^nT^{-(n-j)}E_j\right).
\]
Thus $\pi_*\widehat\mu=\mu$ and $\pi\circ \widehat T=T\circ\pi$.
The system $(\widehat X,\widehat T,\widehat\mu)$ is called the
\emph{natural extension} of $(X,T,\mu)$; see \cite[Theorem 3.1.5]{Aaronson1997} and \cite[Theorem~6.4]{AaronsonOverview}.

\begin{lemma}\label{erg:natural}
Let \(T\) be a measure-preserving transformation on \(X\) with respect to \(\mu\). Then for every measurable set \(\widehat A\subset\widehat X\), there exists a measurable function \(p_{\widehat A}:X\to[0,1]\) such that
\begin{equation}\label{erg:conditional}
 \widehat\mu\left(\widehat A\cap\pi^{-1}(E)\right)
 =\int_Ep_{\widehat A}\,d\mu
\end{equation}
for each measurable \(E\subset X\). If \(T\) is conservative and ergodic, then so is \(\widehat T\).
\end{lemma}

\begin{proof}
The measure \(E\mapsto\widehat\mu(\widehat A\cap\pi^{-1}(E))\) is bounded above by \(\mu\). Therefore, the Radon--Nikodym theorem yields the required function \(p_{\widehat A}\) taking values in \([0,1]\). The second assertion follows directly from \cite[Theorem~6.5]{AaronsonOverview}.
\end{proof}

\begin{lemma}[Kac's formula for induced observables]\label{erg:reward}
Suppose $T$ preserves $\mu$ and is conservative and ergodic.
Let $A\subset X$ be measurable with $0<\mu(A)<\infty$ and write
$\mu_A=\mu|_A/\mu(A)$. For almost every $x\in A$, define
\[
 r_A(x)=\min\{n\ge1:T^n(x)\in A\}\quad\text{and}\quad
 T_A(x)=T^{r_A(x)}(x).
\]
Then $T_A$ preserves $\mu_A$, and every
nonnegative measurable $Q$ satisfies
\begin{equation*}
 \int_A\sum_{j=0}^{r_A(x)-1}Q(T^jx)\,d\mu(x)=\int_XQ\,d\mu.
\end{equation*}
The sum on the left is called the \emph{induced observable} $Q_A$ of $Q$.
For the $N$-th return the right-hand side is multiplied by $N$.
\end{lemma}
For $Q\equiv1$, this is the classical Kac formula
\cite[Chapter 1, Theorem~3.6]{Krengel1985}.
\begin{proof}
By Kakutani's theorem \cite[Chapter 1, Theorem~3.7]{Krengel1985}, the return map preserves the measure. If \(T\) is invertible, the tower levels \(T^j A_j\) (with \(A_j=\{x\in A:r_A(x)>j\}\)) partition \(X\) up to null sets. Applying Tonelli's theorem and invariance, we obtain
\[
 \int_A\sum_{j<r_A}Q\circ T^j\,d\mu
 =\sum_{j\ge0}\int_{A_j}Q\circ T^j\,d\mu
 =\sum_{j\ge0}\int_{T^jA_j}Q\,d\mu=\int_XQ\,d\mu.
\]
For a noninvertible \(T\), we apply the invertible case to \(\widehat A=\pi^{-1}(A)\) in the natural extension, which is conservative and ergodic by Lemma~\ref{erg:natural}. Since \(\pi\circ\widehat T^j=T^j\circ\pi\), the return times satisfy \(r_{\widehat A}=r_A\circ\pi\). The identity then follows from \(\pi_*\widehat\mu=\mu\). Finally, summing the induced observable over \(N\) iterates of the measure-preserving map \(T_A\) establishes the last assertion.
\end{proof}

\subsection{Pressure and Bowen's formula}\label{pre:pressure-framework}

For a continuous map $T$ of a compact metric space $X$ and a
continuous potential $\varphi$, write $P(T,\varphi)$ for the topological
pressure.
We use the open distance-expanding framework of
\cite[Chapters~4--6]{PU2010}: $T$ is open and surjective, and for
some $N\ge1$, $\eta>0$, and $\lambda>1$,
\[\text{$d(T^Nx,T^Ny)\ge\lambda d(x,y)$ whenever $d(x,y)<\eta$}.\]
If $X$ has no isolated points and $T$ is topologically transitive,
then for a H\"older potential $\varphi$ the inverse-fiber transfer operator satisfies
\begin{equation}\label{pre:expanding-transfer}
 (\mathcal L_{T,\varphi}v)(x)=\sum_{T(y)=x}e^{\varphi(y)}v(y),
 \quad
 P(T,\varphi)=\lim_{n\to\infty}\frac1n
 \log\sup_X\mathcal L_{T,\varphi}^n\mathbf1,
\end{equation}
see Proposition~4.4.3 and equations~(5.2.8), (5.2.10) in \cite{PU2010}.
Here \emph{topological transitivity} means that for any nonempty
open sets $V,W\subset X$, there is $n\ge0$ such that $T^n(V)\cap W\ne\varnothing$.

In the conformal case, $X$ is a locally maximal compact invariant
set for a $C^{1+\alpha}$ conformal map defined near $X$ in a smooth
Riemannian manifold, with
$\|D(T^n)(x)\|\ge C\lambda_0^n$ on $X$, where $\lambda_0>1$.
Denote $a(x)=\|DT(x)\|$ and define its \emph{geometric pressure} by
\begin{equation*}
 P_{T,a}(t)=P(T,-t\log a),\quad\forall\, t\ge0.
\end{equation*}

\begin{theorem}[Bowen's formula]\label{pre:bowen}
For the conformal expanding system $T|_X$ described above,
$P_{T,a}$ has a unique nonnegative zero $\delta$ and $
 \dimH X=\delta$.
In particular, $P_{T,a}(t)>0$ if and only if $t<\dimH X$.
\end{theorem}
This is \cite[Corollary~9.1.7]{PU2010}. The nonmixing case follows
from the spectral decomposition \cite[Theorem~4.3.8]{PU2010}.

A canonical conformal expanding system and repeller can be constructed by IFS.
Let $D_0\Subset D$ be disks. A finite family of univalent maps
$\Phi=(\phi_i:D\to D_0)_{i=1}^m$ with $m\geq2$ is called a conformal \emph{iterated
function system} (IFS). Schwarz--Pick Lemma gives a common contraction
factor in the hyperbolic metric of $D$, so there is a unique
nonempty compact \emph{limit set}
$$K=\bigcup_i\phi_i(K)\subset D_0,$$
{see e.g.\,\cite[Section~3.1(3)(i)]{Hutchinson1981}.}
The IFS is \emph{disjoint-type} if the sets $\phi_i(D)$ are
pairwise disjoint. In this case, the holomorphic map
\[
 F_\Phi:\Omega_\Phi=\bigcup_i\phi_i(D)\to D,
 \qquad F_\Phi|_{\phi_i(D)}=\phi_i^{-1},
\]
has $K$ as an expanding repeller, and $F_\Phi|_K$ is conjugate
to the full shift.

\begin{lemma}
\label{pre:orbit-completion}
For a disjoint-type conformal IFS as above, denote
$r_i=\inf_{\overline{D_0}}|\phi_i'|$ for $i=1,\ldots,m$. If
$\sum_{i=1}^m r_i^s\ge1$ for some $s>0$, then $\dimH K\ge s$.
\end{lemma}
\begin{proof}
Since $m\ge2$, the limit set $K$, coded by 
full shift on $m\ge2$ symbols, has no isolated points.
For any word $w=(i_1,\ldots,i_n)$, the composition $\phi_w=\phi_{i_n}\circ\cdots\circ \phi_{i_1}$ is an inverse branch of $F_\Phi^n$.
{Since $K\subset D_0$ and each $\phi_i$ maps $K$ into
$K$, all intermediate points in the chain rule lie in $D_0$. The}
chain rule and \eqref{pre:expanding-transfer} give
\[
 P(F_\Phi|_K,-s\log|F_\Phi'|)
 =\lim_{n\to\infty}\frac1n
 \log\sup_{x\in K}\sum_{|w|=n}|\phi_w'(x)|^s
 \ge\log\sum_i r_i^s\ge0.
\]
Then we obtain $\Hd(K)\geq s$ by Theorem~\ref{pre:bowen}.
\end{proof}

\section{Hyperbolic dimensions of Julia sets with rotation domains}\label{sec:orbit-pair}

In this section, we establish an orbit-pair criterion for the hyperbolic dimension of \(J(f)\) to exceed one. Throughout, \(f\) denotes a rational map of degree \(d\ge2\) with \(F(f)\ne\varnothing\).


\begin{theorem}\label{thm:orbit-pair}
Suppose that \(J(f)\subset \C\) contains critical points of \(f\), and that there exist \(a,b\in F(f)\) whose  orbits lie in a compact set of \(F(f)\cap \C\) and satisfy
\[
\inf_{n\geq0}\,|f^n(a)-f^n(b)|=:\epsilon_0>0.
\]
Then the hyperbolic dimension of \(J(f)\) is strictly larger than \(1\).
\end{theorem}

\begin{proof}[Deduction of Theorem~\ref{thm:rotation-dimension}]
By \cite[Theorem~11.17, Lemma 15.7]{Milnor2006}, a rotation domain ensures that \(J(f)\) contains a critical point. In the rotation coordinate of the first return map of a periodic Siegel disk or Herman ring, choose one point on each of two distinct concentric invariant circles. Their forward orbits have compact closures in \(F(f)\) and remain uniformly separated. Conjugate a point in \(F(f)\) outside the orbits closures to \(\infty\). The hypotheses of Theorem~\ref{thm:orbit-pair} are satisfied.
\end{proof}

\subsection{Tree pressure and hyperbolic pressure}\label{sec:global-pressure}

By M\"obius conjugacy, we may assume  $\infty\in F(f)$. Then
$J(f)\subset\C$ and $M=\sup_{z\in J(f)}|f'(z)|<\infty$.
The set
$$J^*(f)=J(f)\setminus P(f)$$ is backward invariant under $f$, as $f(P(f))\subset P(f)$.\vspace{1pt}

 For a locally maximal hyperbolic set $X\subset J(f)$,
 define $P_X(t)=P(f|_X,-t\log|f'|)$.
 Following \cite[Definition~0.2]{PRLS2004},  the \emph{hyperbolic pressure} of $f$ is
 \begin{equation*}
  P_{\rm hyp}(t)=\sup_X P_X(t),\quad t\ge0.
 \end{equation*}

For $z\in J^*(f)$, all iterated preimages are non-critical, and we define
\begin{equation*}
 Z_n(z,t)=\sum_{f^n(w)=z}|(f^n)'(w)|^{-t},\quad
 P_{\rm tree}(z,t)=\limsup_{n\to\infty}\frac1n\log Z_n(z,t).
\end{equation*}
By applying the weighted construction \eqref{pre:weighted-transfer} to local inverse branches $\Phi=(\phi_i)_{i=1}^d$ of \(f\), with weights \(J=(|\phi_i'|^t)_{i=1}^d\), the  operator \(\mathcal{L}_{\Phi,J}=:\mathcal{L}_t\) has the form

\[
 \mathcal L_tu(z)=\sum_{f(w)=z}|f'(w)|^{-t}u(w),\quad
 \mathcal L_t^n\mathbf1(z)=Z_n(z,t).
\]


\begin{proposition}\label{pre:tree-pressure}
There exists a set $\mathcal E\subset J(f)$ containing $P(f)\cap J(f)$,
with $\dimH\mathcal E=0$, such that for every
$z\in J(f)\setminus\mathcal E$ and $t\ge0$,
\[
 P_{\rm tree}(z,t)=P_{\rm hyp}(t).
\]
In particular, if $P_{\rm tree}(z,t)>0$ for some $z\in J(f)\setminus \EEE$, then
$\hypdim J(f)>t$.
\end{proposition}

The pressure equality is \cite[Theorem~A]{PRLS2004}, with the
exceptional set $\EEE$ from its Definition~0.1. If $P_{\rm hyp}(t)>0$,
some locally maximal hyperbolic set has positive pressure at $t$.
Bowen's formula implies that its Hausdorff dimension exceeds $t$.

\begin{corollary}\label{cor:dimension}
Suppose that for every $z\in J^*(f)$, there exist constants $\rho>1$ and $C>0$ such that for every $n\geq1$,
$$ \mathcal L_1^n\mathbf1(z)\geq C \rho^n. $$
 Then the hyperbolic dimension of \(J(f)\) is strictly larger than \(1\).
\end{corollary}
\begin{proof}
Since $\dimH J(f)>0$
(see \cite[Theorem~1]{Garber1978}) and
$\dimH\mathcal E=0$, there exists a point $z$ in $J(f)\setminus\mathcal E\subset J^*(f)$.
The assumed growth estimate shows that
\[
 P_{\rm tree}(z,1)
 =\limsup_{n\to\infty}\frac1n\log\mathcal L_1^n\mathbf1(z)
 \ge\log \rho>0.
\]
It then follows from Proposition~\ref{pre:tree-pressure} that  $\hypdim J(f)>1$.
\end{proof}
We will verify this growth estimate under the hypotheses of
Theorem~\ref{thm:orbit-pair}.

\subsection{The orbit-pair argument}

As outlined in the introduction, we track the two  orbits in the Fatou set  by constructing a meromorphic one-form whose poles move along these orbits.

Let
$a,b$ satisfy the orbit assumptions of Theorem~\ref{thm:orbit-pair},
and write $a_n=f^n(a)$ and $b_n=f^n(b)$ for $n\ge0$. Define meromorphic one-forms
\[
 \omega_n=\big(\frac{1}{z-a_n}-\frac{1}{z-b_n}\big)\,dz=\varphi_n(z)\,dz.
\]

Near a regular value $z$ of $f$, the push-forward of a
meromorphic one-form is the sum of its pullbacks by the local
inverse branches of $f$. In particular,
\begin{equation}\label{eq:1}
 (f_*\omega_n)(z)
 =\left(\sum_{f(w)=z}\frac{\varphi_n(w)}{f'(w)}\right)dz.
\end{equation}
The key identity is \(f_*\omega_n=\omega_{n+1}\), which means that pushing the one-form forward shifts both poles forward by one iterate. Taking absolute values then yields the desired inequality for \(u_n=|\varphi_n|\).

\begin{lemma}\label{pair:weights}
There are constants $0<c\le C$, independent of $n$, such that
\[
 c\le u_n\le C \text{ on }J(f)\quad\text{and}\quad
 \mathcal L_1u_n\ge u_{n+1}\text{ on }J^*(f).
\]
\end{lemma}

\begin{proof}
For each $n\geq0$, define a  real-value function $u_n$ on $J(f)$ by
\[
 u_n(z)=|\varphi_n(z)|=\frac{|a_n-b_n|}{|z-a_n|\,|z-b_n|}.
\]
By the orbit
assumptions,  
both the numerator and denominator is uniformly (with respect to $z\in J(f)$ and $n$)
bounded above and away from zero.

To verify the push-forward identity $f_*\omega_n=\omega_{n+1}$, fix $z\in J^*(f)$ and consider the rational map
$R_z(s)=1/(f(s)-z)$. Its poles are the preimages $w$ of $z$, which are all
simple, with residues $1/f'(w)$. Since $\infty\in F(f)$, the
function $R_z$ is bounded at infinity. Thus its partial fraction
expansion has the form
\[
 R_z(s)=C_z+\sum_{f(w)=z}\frac{1}{f'(w)(s-w)}.
\]
It then follows that
\[
\varphi_{n+1}(z)=R_z(b_n)-R_z(a_n)=\sum_{f(w)=z}\frac{\varphi_n(w)}{f'(w)}.
\]
Hence $f_*\omega_n=\omega_{n+1}$ by \eqref{eq:1}, and  triangle inequality yields
\[
 u_{n+1}(z)\le\sum_{f(w)=z}\frac{u_n(w)}{|f'(w)|}
 =(\mathcal L_1u_n)(z),
\]
as claimed in the lemma.
\end{proof}

\begin{lemma}\label{pair:critical-gain}
Let $c\in J(f)$ be a critical point of $f$, and set $v=f(c)$. Then
\[
 \mathcal L_1\mathbf1(z)\rightarrow+\infty
 \ \ \text{as}\ \ z\to v,\quad\forall\ z\in J^*(f).
\]
\end{lemma}
\begin{proof}
The local mapping theorem gives, for every $z$ sufficiently close to $v$, there exists
a preimage $w$ near $c$, and $w\to c$ as $z\to v$.
For $z\in J^*(f)$, backward invariance gives $w\in J^*(f)$ and
$f'(w)\ne0$. Since $f'(w)\to f'(c)=0$,
\[
 \mathcal L_1\mathbf1(z)\ge\frac1{|f'(w)|}\longrightarrow+\infty,
\]
which completes the proof of the claim.
\end{proof}

\begin{proof}[Proof of Theorem~\ref{thm:orbit-pair}]

Let $u_n,c$ and $C$ be as in Lemma~\ref{pair:weights}, and
choose a critical value $v\in J(f)$. By
Lemma~\ref{pair:critical-gain}, there is a neighborhood $V$ of
$v$ such that
\[
 \mathcal L_1\mathbf{1}(z)\ge(C+1)/c
\]
for every $z\in V\cap J^*(f)$. Since \(c\le u_n\le C\) on \(J(f)\), it follows that
\[
 \mathcal L_1u_n(z)
 \ge c\mathcal L_1\mathbf{1}(z)
 \ge C+1
 \ge u_{n+1}(z)+1
\]
for all \(z\in V\cap J^*(f)\). Meanwhile, for each \(z\in J^*(f)\), the baseline inequality \(\mathcal L_1u_n(z)\ge u_{n+1}(z)\) holds by Lemma~\ref{pair:weights}. Combining these estimates and setting \(Y:=J(f)\cap V\), we obtain
\begin{equation}\label{pair:strict-gain}
 \mathcal L_1u_n\ge u_{n+1}+\mathbf{1}_Y
\text{ on }J^*(f).
\end{equation}

By topological exactness \cite[Lemma~3.12]{McMullen1994}, there exists $N\ge1$
such that $f^N(Y)=J(f)$. Then for any $z\in J^*(f)$, there exists a point
$y\in Y$ with  $f^N(y)=z$. Backward invariance yields
$y\in J^*(f)$, and recall that $|(f^N)'(y)|\le M^N$, where $M$ is defined in
Section~\ref{sec:global-pressure}. Thus
\begin{equation}\label{pair:spread-gain}
 \mathcal L_1^N\mathbf{1}_Y(z)
 =\sum_{f^N(x)=z}\frac{\mathbf{1}_Y(x)}{|(f^N)'(x)|}\ge \frac{1}{|(f^N)'(y)|}
 \ge M^{-N}.
 \end{equation}

Set $L=N+1$ and $\varepsilon=M^{-N}/C>0$. Applying
$\mathcal L_1^N$ to \eqref{pair:strict-gain}, and using
positivity, the baseline inequality and
\eqref{pair:spread-gain}, we have
\[
 \mathcal L_1^Lu_n
 \ge u_{n+L}+M^{-N}
 \ge(1+\varepsilon)u_{n+L}\text{\ \ on\ \ }J^*(f),
\]
 where the last inequality follows from $u_{n+L}\le C$. Iterating
this estimate and using $\mathcal L_1u_j\ge u_{j+1}$ for the
remaining $r$ steps, where $n=kL+r$ and $0\le r<L$,  we obtain that
\[
 \mathcal L_1^nu_0\ge(1+\varepsilon)^ku_n\text{\ \ on\ \ }J^*(f).
\]
Since $c\le u_n$ and $u_0\le C$, it follows that, for every $z\in J^*(f)$ and $n\ge1$,
\[
\mathcal L_1^n\mathbf{1}(z)
 \ge\frac{c}{C}(1+\varepsilon)^k
 \ge\frac{c}{C(1+\varepsilon)}\rho^n,\quad\text{with }
 \rho=(1+\varepsilon)^{1/L}.
\]
Then Corollary \ref{cor:dimension} completes the proof of this theorem.
\end{proof}

\section{\Bla model and invariant boundary measures}\label{sec:measure}

Let $U$ be a simply connected $f$-invariant immediate parabolic
basin. Its associated parabolic point $z_0$ is fixed with
multiplier $1$. By a  M\"obius conjugacy, 
we may assume that  $\infty\notin U$, $z_0=0$, and
\begin{equation}\label{pre:normal1}
 f(z)=z+a_{q+1}z^{q+1}+O(z^{q+2}),\qquad a_{q+1}\ne0,\quad q\ge1.
\end{equation}

We construct an infinite invariant measure on $\partial U$ and
use Fatou coordinates and Hardy estimates to prove that
$\log|f'|$ is integrable with respect to this measure.
Using an outer-function identity, we then show that its integral equals
the corresponding integral in the model coordinate.

\subsection{Real Blaschke product model}
Since $U$ is an $f$-invariant immediate parabolic basin, $f|_U$ is proper and has degree $d_U=:d\ge2$.

\begin{proposition}\label{pro:model}
There exist a  Riemann mapping $h:\H\to U$ and a  real \Bla of degree $d$
\begin{equation}\label{pre:boole-form}
 B(w)=w-\sum_{j=1}^{d-1}\frac{c_j}{w-t_j},
 \qquad t_j\in\Real,\quad c_j>0.
\end{equation}
such that $f\circ h=h\circ B$ on $\H$, $J(B)=\wh{\R}$, and
$
 h^*(\infty):=\angle\lim_{w\to\infty}h(w)=0.
$
\end{proposition}

\begin{proof}
Clearly, the
disk model of $f|_U$ is a finite Blaschke product. By
\cite[Section~3.2, Lemma~2]{BuffEpstein2002}, its Julia set is the
unit circle and its unique nonrepelling fixed point is parabolic
with multiplier $1$ and two attracting petals. Conjugate this fixed
point to $\infty$ and denote the resulting Riemann map by
$h:\mathbb H\to U$. By reflection, we have
\[
 B(w)=\alpha w+\beta-\sum_{j=1}^{d-1}\frac{c_j}{w-t_j},
 \qquad \alpha,c_j>0,\quad \beta,t_j\in\mathbb R.
\]
The multiplier $1$ at infinity gives $\alpha=1$,
and multiplicity $3$ implies $\beta=0$. This proves
\eqref{pre:boole-form} and $J(B)=\widehat{\mathbb R}$.

To identify the boundary value, choose a Fatou coordinate on an
attracting petal in $U$ and a curve $\gamma(t)$ in the petal such that
$\gamma(t+1)=f(\gamma(t))$ and $\gamma(t)\to0$. The inverse image of
its segment $\gamma([0,1])$ is compact in $\mathbb H$. The
Denjoy--Wolff theorem therefore gives
$h^{-1}(\gamma(t))\to\infty$. It follows from Lindel\"of's principle for univalent
maps \cite[Theorem~2]{LehtoVirtanen1957} that $h^*(\infty)=0$.
\end{proof}

\begin{lemma}\label{pre:boole}
The map $B|_\R$ preserves the measure $dx$ and is conservative and ergodic. Write $c=\sum_jc_j$. If
$B^n(w_0)=x_n+iy_n$, $w_0\in\H$, then
\begin{equation}\label{eq:11}
 \sup_n|x_n|<\infty\quad\text{and}\quad y_n\sim\sqrt{2cn}.
\end{equation}
\end{lemma}
\begin{proof}
Preservation of $dx$, conservativity, and ergodicity
follow from \cite[Proposition~2.3 and Theorem~3.4]{Aaronson1978}.

Taking real and imaginary parts in \eqref{pre:boole-form},
we obtain
\begin{equation*}
 x_{n+1}-x_n
=-\sum_{j=1}^{d-1}\frac{c_j(x_n-t_j)}
{(x_n-t_j)^2+y_n^2},\quad
y_{n+1}
=y_n\left(1+\sum_{j=1}^{d-1}\frac{c_j}
{(x_n-t_j)^2+y_n^2}\right).
\end{equation*}
Note that \(y_n\ge y_0\). If \(x_n \notin [\min t_j,\max t_j]\), the increment \(x_{n+1}-x_n\) has modulus at most \(c/(2y_0)\) and points inward toward this interval. Thus \(x_n\) is bounded. 
The second recurrence then forces $y_n\to\infty$
and implies $y_{n+1}=y_n(1+c/y_n^2+O(y_n^{-4}))$.
Squaring this relation gives \(y_{n+1}^2-y_n^2=2c+O(y_n^{-2})\), which proves \eqref{eq:11}.
\end{proof}

We call $w$ the \emph{model coordinate} and $z=h(w)$ the
\emph{original coordinate}. By Theorem~\ref{pre:hardy}, the nontangential
 boundary map  $h^*$ is defined and finite
almost everywhere, and
\begin{equation*}
 f\circ h^*(x)=h^*\circ B(x)\quad\text{for a.e. }x\in\R.
\end{equation*}
The measure $\mu_\infty:=(h^*)_*dx$ is $f$-invariant. It has the same null sets as harmonic
measure, which is the pushforward of $dx/[\pi(1+x^2)]$ from the basepoint $i$.

\subsection{Integrability of the logarithmic derivative}
Let $\eta_B$ be the inverse germ of $B$ fixing $\infty$,
so that $\eta_B(w)=w+c/w+O(w^{-2})$. For $\epsilon\in\{-1,1\}$, let
$D_\epsilon$ be its real-symmetric attracting petal containing the
real tail of sign $\epsilon$, and set $b_\epsilon=\eta_B|_{D_\epsilon}$.
For a large $r_0>0$, the intervals
$I_1=[r_0,b_1(r_0)]$ and $I_{-1}=[b_{-1}(-r_0),-r_0]$ are fundamental
intervals: the $b_\epsilon^n(I_\epsilon)$ partition the corresponding tail
$T_\epsilon$. Fix a bounded upper rectangle
$\Omega_\epsilon\subset D_\epsilon\cap\H$ whose lower side contains
$I_\epsilon$ in its interior, and fix a point $w_\epsilon\in\Omega_\epsilon$.

\begin{lemma}\label{pre:tails}
Uniformly for $x\in I_\epsilon$, we have
\begin{equation}\label{pre:source-tail}
 b_\epsilon^n(x)\sim\epsilon\sqrt{2cn},\quad
 0<(b_\epsilon^n)'(x)\le C(n+1)^{-1/2}.
\end{equation}
For $R_{\epsilon,n}=h\circ b_\epsilon^n$, we have
\begin{equation}\label{pre:physical-tail}
 |R_{\epsilon,n}(w_\epsilon)|\asymp n^{-1/q},\quad
 |R_{\epsilon,n}'(w_\epsilon)|=O(n^{-1-1/q}).
\end{equation}
\end{lemma}
\begin{proof}
By Theorem~\ref{pre:fatou}\,(4), we may choose $D_\epsilon$ so that
its real-symmetric Fatou coordinate $\Phi_\epsilon$ maps it onto
$\{\operatorname{Re}\zeta>s_0\}$. Its inverse $\Psi_\epsilon$ satisfies
$$\Phi_\epsilon(w)\sim w^2/(2c),\quad \Psi_\epsilon(\zeta)\sim\epsilon\sqrt{2c\zeta},\quad \Psi_\epsilon'(\zeta)=O(|\zeta|^{-1/2}).$$  Applying these estimates to
$b_\epsilon^n=\Psi_\epsilon(n+\Phi_\epsilon)$ on $I_\epsilon$, we obtain
\eqref{pre:source-tail}.

To prove \eqref{pre:physical-tail}, we first show that
$R_{\epsilon,n}\to0$ locally uniformly on $D_\epsilon\cap\H$.
Set
\[
 V_\epsilon=\{\operatorname{Re}\zeta>s_0,\ \epsilon\operatorname{Im}\zeta>0\}
 \quad\text{and}\quad H_t(\zeta)=h\bigl(\Psi_\epsilon(\zeta+t)\bigr),\quad t\ge0.
\]
Real symmetry, univalence, and the sign of $\Psi_\epsilon'$ on the
real axis together imply that  $\Psi_\epsilon(V_\epsilon)=D_\epsilon\cap\H$.

The family $(H_t)$ is normal because $H_t(V_\epsilon)\subset U$.
As $t\to\infty$, the asymptotic relation
$\Psi_\epsilon(\zeta+t)\sim\epsilon\sqrt{2ct}$ holds locally
uniformly in $\zeta$, so these points leave every compact
subset of $\mathbb H$.
Since $h$ maps $\mathbb H$ conformally onto $U$, every limit
of $(H_t)$ along a sequence $t_j\to\infty$ takes values in
$\partial U$ and is constant by the open mapping theorem.
Passing to the limit in
\[
 f\circ H_t(\zeta+1)=H_t(\zeta),
\]
it follows that each such constant is a fixed point of $f$.

For a fixed $\zeta_0\in V_\epsilon$, the curve
$t\mapsto H_t(\zeta_0)$ has a connected cluster set.
This set is contained in the finite set of fixed points of $f$,
so consists of a single point.
Thus $H_t$ converges locally uniformly to a fixed point $z_*$.
Note that the Jordan arc $\Psi_\epsilon(\zeta_0+t)$ lands at $\infty$.
By Lindel\"of's principle and Proposition~\ref{pro:model},
we have $z_*=h^*(\infty)=0$.
Taking $t=n$ gives the required convergence.

Let $\eta_f$ be the inverse germ of $f$ fixing $0$. It follows that $R_{\epsilon,n+1}=\eta_f\circ R_{\epsilon,n}$ near $w_\epsilon$ for
large $n$. Since $R_{\epsilon,n}\to 0$ as $n\to\infty$, this backward orbit eventually enters an attracting petal of
$\eta_f$. Let $\varphi_\epsilon$ be a Fatou coordinate on
this petal and $\psi_\epsilon=\varphi_\epsilon^{-1}$.
For some fixed $N$, we have
\[
 R_{\epsilon,n}(w)=\psi_\epsilon\bigl(
 n-N+\varphi_\epsilon(R_{\epsilon,N}(w))\bigr)
\]
near $w_\epsilon$. By the inverse Fatou asymptotics
\eqref{pre:fatou-asymptotics},  the estimate \eqref{pre:physical-tail} holds.
\end{proof}

\begin{lemma}\label{lem:meas:general}
The measure $\mu_\infty$ is locally finite on $\overline{\mathbb C}\setminus\{0\}$.
If $Q$ is measurable, $|Q(z)|=O(|z|^q)$ near $0$, and $Q$ is bounded
elsewhere except for finitely many at most logarithmic singularities,
then $Q\in L^1(\mu_\infty)$.
\end{lemma}
\begin{proof}
Set $u(z)=\min\{|z|^q,1\}$, with $u(\infty)=1$.
For each finite singularity $c\ne0$, choose
$0<\rho_c<|c|/4$ and set
$\ell_c(z)=\log^+(\rho_c/|z-c|)$, and at infinity use
$\ell_\infty(z)=\log^+|z|$.
Since $|Q|\le C(u+\sum_c\ell_c)$ and
$\mu_\infty=(h^*)_*dx$, it suffices to prove
\[
 \left(u+\sum_c\ell_c\right)\circ h^*\in L^1(dx).
\]
Lemma~\ref{pre:local-log} shows the integrability on bounded
intervals, so we only need to deal with the two real tails.

Fix $\epsilon\in\{-1,1\}$ and write
$R_n=R_{\epsilon,n}$, $a_n=R_n(w_\epsilon)$,
$d_n=R_n'(w_\epsilon)$. Choose
\[
 \frac{q}{2(q+1)}<\eta<\frac12\quad\text{and}
 \quad \delta=(1+1/q)\eta>\frac12.
\]
By Corollary~\ref{cor:Hardy} and Lemma~\ref{pre:tails}, we obtain
\[
 \int_{I_\epsilon}u(R_n^*)\,dx
 =O(n^{-1}+n^{-\delta})\quad\text{and}\quad
 \int_{I_\epsilon}\ell_c(R_n^*)\,dx=O(n^{-\delta}).
\]
The first estimate follows from
$u(z)\le C(|a_n|^q+|z-a_n|^\eta)$.
For each finite $c$, injectivity of $h$ and escape of
$b_\epsilon^n(\Omega_\epsilon)$ imply
$c\notin R_n(\Omega_\epsilon)$ for all sufficiently large $n$.
Together with $|a_n-c|\asymp1$, this allows us to apply
the logarithmic estimate.
At infinity, for sufficiently large $n$, we use
$\log^+|z|\le C_\eta|z-a_n|^\eta$.

The boundary values satisfy
$R_n^*=h^*\circ b_\epsilon^n$ almost everywhere on $I_\epsilon$.
Changing variables on the fundamental intervals yields
\[
 \begin{aligned}
\int_{T_\epsilon}\left(u+\sum_c\ell_c\right)(h^*(x))\,dx
\le C\sum_{n\ge0}(n+1)^{-1/2}
     \int_{I_\epsilon}\left(u+\sum_c\ell_c\right)(R_n^*(x))\,dx.
 \end{aligned}
\]
The finitely many initial intervals are handled by
Lemma~\ref{pre:local-log}. The remaining sum is bounded by a
constant multiple of
\[
 \sum_{n\ge1}n^{-1/2}(n^{-1}+n^{-\delta})<\infty.
\]
Hence $u+\sum_c\ell_c$, and therefore $Q$, is integrable.
Since $u$ is bounded below outside every neighborhood of $0$,
$\mu_\infty$ is locally finite away from $0$.
\end{proof}

\begin{proposition}\label{meas:integrable}
The measure \(\mu_\infty\) is \(\sigma\)-finite, and \(\log|f'|, \log f^\#\in L^1(\mu_\infty)\). In the model coordinate, the functions \(a=\log B'\) and \(b=\log|f'|\circ h^*\) belong to \(L^1(dx)\), with \(a>0\) almost everywhere.
\end{proposition}
\begin{proof}
From \eqref{pre:boole-form}, we conclude that
$B'(x)=1+\sum_jc_j/(x-t_j)^2>1$, which implies that 
 $a$ is positive, has only finitely many logarithmic
singularities, and is $O(x^{-2})$ at infinity.
Hence $a\in L^1(dx)$.

In the original coordinate,
$\log|f'|$ and $\log f^\#$ are $O(|z|^q)$ near $0$
by \eqref{pre:normal1}, and have at most finitely many
logarithmic singularities elsewhere. Then they are
 integrable by
Lemma~\ref{lem:meas:general}.
Since $\mu_\infty=(h^*)_*dx$, we also obtain
$b=\log|f'|\circ h^*\in L^1(dx)$.
By Lemma~\ref{pre:local-log},
$\mu_\infty(\{0\})=0$.
Together with local finiteness away from $0$,
the measure $\mu_\infty$ is $\sigma$-finite.
\end{proof}

\subsection{Equality of integrals}
\begin{proposition}\label{meas:identity}
With the notation above, we have
\begin{equation}\label{meas:positive-identity}
 0<\int_\R a\,dx=\int_\R b\,dx
   =\int_{\overline{\mathbb C}}\log f^\#\,d\mu_\infty<\infty.
\end{equation}
\end{proposition}
\begin{proof}
Differentiating $f\circ h=h\circ B$, we obtain a  zero-free holomorphic ratio
\begin{equation}\label{meas:ratio}
 R_0(w)=\frac{h'(B(w))}{h'(w)}=\frac{f'(h(w))}{B'(w)},
\end{equation}
where the last quotient has removable singularities.
For a Möbius transformation $\beta:\D\to\mathbb H$, we have
$R_0\circ \beta=(f'\circ h\circ \beta)/(B'\circ \beta)$.
Lemma~\ref{pre:outer}, with cancellation of the common 
factors, shows that this zero-free holomorphic quotient is outer.
Then its logarithm $u=\log|R_0|$ has the Poisson representation
\begin{equation}\label{meas:poisson}
 u(s+it)=\frac1\pi\int_\R
       \frac{t(b(x)-a(x))}{(x-s)^2+t^2}\,dx.
\end{equation}
For $w_n=B^n(w_0)=x_n+iy_n$ and $z_n=h(w_n)$, we have
$y_n\asymp\sqrt n$, $x_n=O(1)$ by Lemma \ref{pre:boole}, and $|z_n|\asymp n^{-1/q}$ by the orbit asymptotics in Theorem~\ref{pre:fatou}(4).
The normal form \eqref{pre:normal1} gives
$f'(z_n)=1+O(|z_n|^q)=1+O(n^{-1})$, while
\eqref{pre:boole-form} and $y_n\asymp\sqrt n$ imply
$B'(w_n)=1+O(n^{-1})$. Hence 
$u(w_n)=O(n^{-1})$ by \eqref{meas:ratio}. Since $b-a\in L^1(dx)$,
dominated convergence in \eqref{meas:poisson} implies that
\[
 \int_\R(b-a)\,dx
 =\lim_{n\to\infty}\int_\R
    \frac{y_n^2(b(x)-a(x))}{(x-x_n)^2+y_n^2}\,dx
 =\lim_{n\to\infty}\pi y_nu(w_n)=0.
\]
The common integral is finite and positive by Proposition~\ref{meas:integrable}.

For the spherical correction, set $\phi=\log(1+|h^*|^2)$ and
$\Delta=\phi-\phi\circ B=(\log f^\#-\log|f'|)\circ h^*$.
Then $\Delta\in L^1(dx)$ and $\phi\in L^1_{\rm loc}(dx)$.
On a bounded interval $I$ of positive length, let $B_I=B^{\tau_I}$ be
the first-return map. By applying Lemma~\ref{erg:reward} to $\Delta$, we obtain
\[
 \int_\R\Delta\,dx
 =\int_I\sum_{j<\tau_I(x)}\Delta(B^jx)\,dx
 =\int_I(\phi-\phi\circ B_I)\,dx=0,
\]
where the last equality follows from invariance of $dx|_I$ and
$\phi|_I\in L^1(I)$. Pushing forward by $h^*$ proves the remaining equality.
\end{proof}

\section{Compatible return inverse branches}\label{ind:section}

We construct the return system of Proposition~\ref{ind:proposition}.
Keep the notation of Section~\ref{sec:measure}, and set
\begin{equation*}
 m=dx|_{\R},\qquad a=\log B',\qquad b=\log|f'\circ h^*|.
\end{equation*}

\begin{proposition}[Compatible full-cover returns]\label{ind:proposition}
There are bounded simply connected domains $V_s,V_p$, disks
$W_s,W_p,S_0,P_0,D_s,D_p$, a connected open set $O$, and a measurable
set $E\subset V_s\cap\R$, with
\[
 \overline{V_s}\subset S_0\Subset D_s\Subset W_s,\qquad
 \overline{V_p}\subset P_0\Subset D_p\Subset W_p,\qquad
 0<m(E)<\infty,
\]
such that $O\subset V_s\cap\Halfplane$ and $h(O)\subset V_p$.
Each \(x\in E\) has a \emph{nontangential access} through \(O\), meaning that every Stolz cone in \(\mathbb H\) at \(x\) of fixed aperture lies in \(O\) after sufficiently short truncation.
The model disks $W_s,D_s,S_0$ are symmetric about $\R$.
{There is a countable family of matched inverse-branch pairs}
$(\Gamma_i,g_i)_{i\in\Lambda}$, with times $n_i\ge1$, having the following properties.
\begin{enumerate}
\item\label{ind:part-branches}
The branches are univalent on $D_s,D_p$, respectively, and
\begin{equation*}
 B^{n_i}\Gamma_i=\operatorname{id},\quad f^{n_i}g_i=\operatorname{id},
 \quad h\Gamma_i=g_ih\text{ on }O,\quad \Gamma_i(O)\subset O.
\end{equation*}
Moreover, we have the partition $E=\bigsqcup_i\Gamma_i(E)$ up to a null set, and the open sets
$g_i(h(O))$ are pairwise disjoint.
{For each $i$, the boundary values satisfy
$h^*\circ\Gamma_i=g_i\circ h^*$ almost everywhere on $E$.}\vspace{2pt}
\item\label{ind:part-geometry}
For some $\kappa<1$,
\[
 \Gamma_i(\overline{D_s})\subset S_0,\quad
 g_i(\overline{D_p})\subset P_0,\quad
 \sup_{D_s}|\Gamma_i'|,\ \sup_{D_p}|g_i'|\le\kappa.
\]
Every finite subsystem of $\{g_i\}$ has its limit set in $\partial U$.\vspace{2pt}
\item\label{ind:part-probability}
The map $G:E\to E$, defined as $G=B^{n_i}$ on $\Gamma_i(E)$, {preserves a probability measure}
$\nu=\rho\,m|_E$, where $\rho$ is strictly positive and real analytic
on $D_s$.\vspace{2pt}
\item\label{ind:part-integrals}
Writing $\tau=n_i$ on $\Gamma_i(E)$, we have
\begin{equation}\label{ind:reward}
 \int_E\sum_{j=0}^{\tau(x)-1}
       \bigl(a(B^jx)+|b(B^jx)|\bigr)\,d\nu(x)<\infty.
\end{equation}
In particular,
$
 \alpha=\log G',\, \beta=\log|(f^\tau)'\circ h^*|\in L^1(\nu)$
 and satisfy
\begin{equation}\label{ind:equal-means}
 \int_E\alpha\,d\nu=\int_E\beta\,d\nu>0.
\end{equation}
\end{enumerate}
\end{proposition}

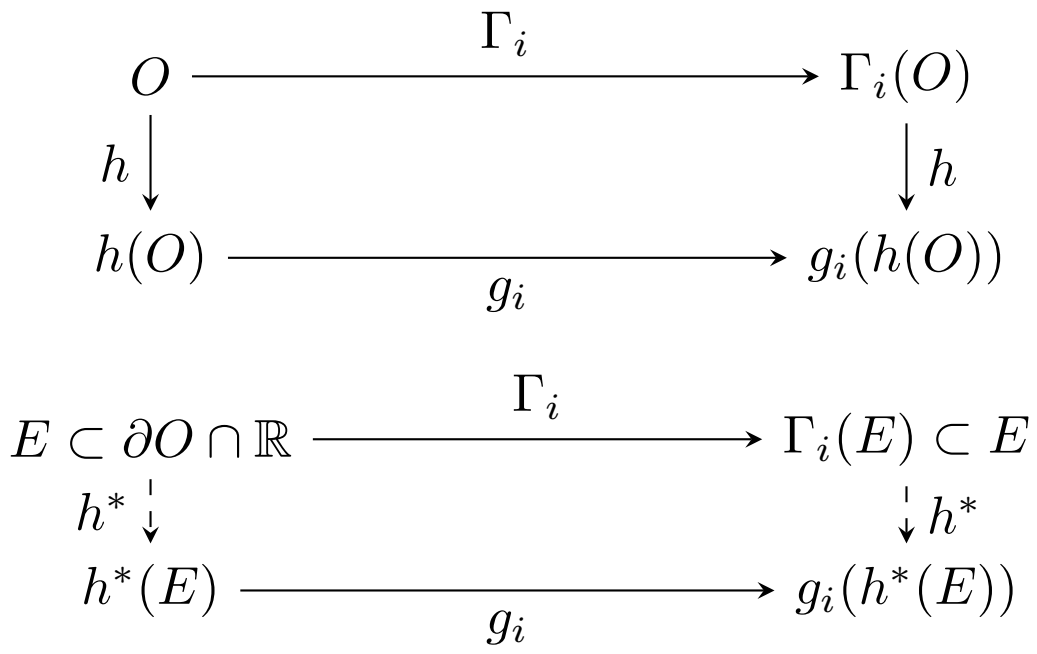
\begin{figure}[htbp]
\centering
\begin{tikzpicture}[>=stealth, every node/.style={font=\small}]
\node (o) at (0,1.2) {$O$};
\node (go) at (5,1.2) {$\Gamma_i(O)$};
\node (ho) at (0,0) {$h(O)$};
\node (gho) at (5,0) {$g_i(h(O))$};
\draw[->] (o) -- node[above] {$\Gamma_i$} (go);
\draw[->] (ho) -- node[below] {$g_i$} (gho);
\draw[->] (o) -- node[left] {$h$} (ho);
\draw[->] (go) -- node[right] {$h$} (gho);
\node (e) at (0,-1.2) {$E\subset\partial O\cap\mathbb R$};
\node (ge) at (5,-1.2) {$\Gamma_i(E)\subset E$};
\node (he) at (0,-2.2) {$h^*(E)$};
\node (ghe) at (5,-2.2) {$g_i(h^*(E))$};
\draw[->] (e) -- node[above] {$\Gamma_i$} (ge);
\draw[->,dashed] (e) -- node[left] {$h^*$} (he);
\draw[->,dashed] (ge) -- node[right] {$h^*$} (ghe);
\draw[->] (he) -- node[below] {$g_i$} (ghe);
\end{tikzpicture}
\caption{Matched branches on the access $O$. The sets $\Gamma_i(E)$
cover $E$ modulo a null set, while the sets $g_i(h(O))$ are disjoint.
The dashed arrows denote boundary values almost everywhere. }
\end{figure}

Section~\ref{ind:common-domains} constructs the required disks, the access \(O\), and the set \(E\). Section~\ref{ind:maximal-returns} selects the inverse branches and proves parts~(1) and~(2) of Proposition~\ref{ind:proposition}. Section~5.3 proves parts~(3) and~(4) of the same proposition.


\subsection{Common domains and accesses}\label{ind:common-domains}
We start by constructing the common disk $W_p$ in the original coordinate. This construction relies on the following result. 
\begin{proposition}
\label{pro:jove}
Let $\widehat\mu_\infty$ denote the natural-extension measure of
$(\partial U,f,\mu_\infty)$.  For $\widehat\mu_\infty$-almost every
backward orbit $\widehat z=(z_0,z_{-1},\ldots)$, there exists
$0<r=r(\widehat z)<1$ such that, for every $n\ge1$, there exists a univalent map
\[
 g_n:D_\#(z_0,r)\longrightarrow\overline{\mathbb C}
\]
satisfying $f^n\circ g_n=\operatorname{id}$ and $g_n(z_0)=z_{-n}$.
\end{proposition}

This is a special case of \cite[Theorem~5.4(i)]{Jove2025}:
the finite Blaschke model extends holomorphically across its
Denjoy--Wolff point $\infty$; Propositions~\ref{meas:integrable}
and~\ref{meas:identity} give $\log f^\#\in L^1(\mu_\infty)$ and a
positive integral; the hypothesis on singular values holds because $f$
is rational. We will give an independent
proof of this proposition in Appendix A.
\vspace{3pt}

Let $(\widehat X,\widehat B,\widehat m)$ be the natural extension of
$(\R,B,m)$, and let $\pi(\widehat x)=x_0$.

\begin{lemma}\label{int:block}
There are a block $\widehat{C}\subset\widehat X$ of finite positive measure
and a disk $W_p$ intersecting $\partial U$ such that all inverse branches specified by every
$\widehat x\in \widehat{C}$ are univalent on $W_p$, and their initial points
$h^*(x_0)$ lie compactly inside $W_p$.
\end{lemma}
\begin{proof}
After removing a null set, the map
$
 \widehat h(\widehat x)
 =(h^*(x_0),h^*(x_{-1}),\ldots)
$
intertwines the two natural extensions and satisfies
$(\widehat h)_*\widehat m=\widehat\mu_\infty$.
Thus, by Proposition~\ref{pro:jove}, for almost every $\widehat x$,
all corresponding inverse branches of $f^n$, $n\ge1$, are
univalent on $D_\#(h^*(x_0),r(\widehat x))$ for some
$0<r(\widehat x)<1$.

The admissible radius can be chosen measurably, using a countable basis of disks and rational radii. Choose $N\ge1$ and $0<r<1$ such that
\[
 \wh{C}_0=\{\widehat x:|x_0|\le N,\ r(\widehat x)>r\}
\]
has positive measure. A finite cover of
$\overline{\mathbb C}$ by spherical disks of radius $r/4$
then provides a point $z_*$ for which
\[
 \wh{C}=\{\widehat x\in \wh{C}_0:h^*(x_0)\in D_\#(z_*,r/4)\}
\]
has positive measure. Set \(W_p=D_\#(z_*,r/2)\). Since \(W_p\subset D_\#(h^*(x_0),r(\widehat x))\) for every \(\widehat x\in \wh{C}\), all inverse branches for backward orbits in \(\wh{C}\) are univalent on the common disk \(W_p\). Moreover, their initial points are contained in \(D_\#(z_*,r/4)\Subset W_p\), and the measure satisfies \(0<\widehat m(\widehat C)\le2N<\infty\).
\end{proof}

\begin{lemma}\label{ind:access}
There exist disks $W_s,W_p$ and restricted nice neighborhoods
$V_s\Subset W_s$, $V_p\Subset W_p$, together with a component
$ O$ of $V_s\cap\mathbb{H}\cap h^{-1}(V_p)$,
and a set $E\subset V_s\cap\mathbb{R}$ of positive finite measure, such
that every point of $E$ has a nontangential access through \(O\), and $\widehat m(\wh{C}_E)>0$, where $\wh{C}_E:=\wh{C}\cap\pi^{-1}(E)$.
\end{lemma}
\begin{proof}
Let $X_0\subset\mathbb{R}$ be a full-measure set with
$B^{-1}(X_0)=X_0$, such that $f\circ h^*=h^*\circ B$ on $X_0$ and
$h^*(X_0)$ avoids the grand orbit of the critical points of $f$.
By absolute continuity of $\pi_*(\widehat m|_{\widehat C})$ and
non-atomicity of $\mu_\infty$, we may choose $x_0\in X_0$ such
that $x_0$ and $z_0=h^*(x_0)$ are nonperiodic and
\[
 (x_0,z_0)\in
 \operatorname{supp}\bigl(
 (\pi,h^*\circ\pi)_*(\widehat m|_{\widehat C})\bigr).
\]

Note that $\R\cap \overline{P(B)}=\emptyset$. We can then choose a real-symmetric disk
$W_s\ni x_0$ avoiding this set, so that every inverse branch of $B^n$
extends to $W_s$.
Lemma~\ref{pre:nice} gives restricted nice neighborhoods
$V_s\Subset W_s$ of $x_0$ and $V_p\Subset W_p$ of $z_0$,
together with the disks required by
Proposition~\ref{ind:proposition}.

For $x\in X_0\cap V_s$ with $h^*(x)\in V_p$, every sufficiently
truncated Stolz cone at $x$ lies in
$V_s\cap\mathbb{H}\cap h^{-1}(V_p)$. The component containing
it is independent of its aperture. By the choice of $(x_0,z_0)$
and countability of the components, there is a component $O$ for which the set $E$ defined below satisfies
$\widehat m(\widehat C_E)>0$.

Let $E$ consist of all $x\in X_0\cap V_s\cap\mathbb{R}$ such that
$h^*(x)\in V_p$ and, for every fixed aperture, the corresponding
Stolz cone at $x$ lies in $O$ after a sufficiently small
truncation. The set $E$ is measurable, as countably many apertures
and truncation heights suffice. Finally, $\pi_*\widehat m=m$ and
boundedness of $V_s$ give $0<m(E)<\infty$.
\end{proof}

Let $\gamma_1,\ldots,\gamma_d$ denote the increasing inverse branches
of $B|_\R$.  A prefix $w=(j_1,\ldots,j_n)$ of a backward orbit,
read from the present to the past, specifies
$$\Gamma_w=\gamma_{j_n}\circ\cdots\circ\gamma_{j_1}.$$
We call $w$ \emph{compatible} if $h\Gamma_wh^{-1}$ on $h(O)\subset W_p$ extends
to a univalent inverse branch $g_w$ of $f^n$ on $W_p$.
This extension is unique.  Set
\[
 \widehat{A}_E=\{\widehat x:\pi(\widehat x)\in E,\
                  \text{every finite prefix of $\wh x$ is compatible}\}.
\]

The following lemma will be used to prove   $E=\bigsqcup_i\G_i(E)$ and  \eqref{ind:reward}.
\begin{lemma}\label{ind:saturation}
The set $\widehat{A}=\widehat{A}_E$ is measurable with $0<\wh{m}(\wh{A})<\infty$. Moreover, there exists $\epsilon>0$ such that 
\begin{equation}\label{ind:conditional-lower}
 p_{\widehat{A}}(x):=\widehat m(\widehat{A}\mid\pi(\wh{x})=x)\ge\varepsilon
 \quad\text{for a.e. }x\in E
\end{equation}
\end{lemma}
\begin{proof}
Note that once the domains are fixed, compatibility depends only on the finite
word, rather than its initial point.  Thus $\widehat{A}$ is a countable
intersection of cylinder unions, hence is measurable, with
$\widehat m(\widehat{A})\le\widehat m(\pi^{-1}E)=m(E)$.

We first verify $\widehat{C}_E\subset \widehat{A}$.  Fix $\widehat x\in \widehat{C}_E$ and a
length-$n$ prefix $w$. By Lemma~\ref{int:block}, the inverse
$g_n$ taking $h^*(x_0)$ to $h^*(x_{-n})$ is univalent on $W_p$.
On a sufficiently short Stolz cone at $x_0$ in $O$, the maps
$h\Gamma_w$ and $g_nh$ are lifts of $h$ under $f^n$ and both
approach $h^*(x_{-n})$.  Since the endpoint is not critical for $f^n$ by the choice
of $X_0$ (in the proof of Lemma \ref{ind:access}),  the two lifts  agree on a shorter cone,
then on $O$ by the identity theorem.  Every prefix is compatible,
so $\widehat{C}_E\subset \widehat{A}$ and $\widehat m(\widehat{A})>0$.

For a word $w$ of length $n$, let
$\widehat C_w=\{\widehat x:x_{-n}=\Gamma_w(x_0)\}$.
Since $x_0=B^n(x_{-n})$,
$\widehat C_w\cap\pi^{-1}(Y)=\{\widehat x:x_{-n}\in\Gamma_w(Y)\}$
for every measurable $Y\subset\R$. Thus, using the $(-n)$-th coordinate marginal
and changing variables, we obtain
\[
 \widehat m(\widehat C_w\cap\pi^{-1}(Y))
 =m(\Gamma_w(Y))=\int_Y\Gamma_w'(x)\,dm(x).
\]
By \eqref{erg:conditional}, we have $p_{\widehat C_w}=\Gamma_w'$ almost
everywhere.
For each $n$, set
\[
 \mathcal C_n=\{w\in\{1,\ldots,d\}^n:
              w|_k\text{ is compatible for }1\le k\le n\}.
\]
The corresponding cylinder unions decrease to $\widehat{A}$ over $E$.
Continuity from above of the conditional probabilities gives
\begin{equation*}
 p_{\widehat{A}}(x)=\lim_{n\to\infty}\sum_{w\in\mathcal C_n}\Gamma_w'(x)\quad\text{for a.e. }x\in E.
\end{equation*}

Since the \(\Gamma_w\) are univalent on \(W_s\) and \(E\Subset W_s\), Koebe distortion gives \(\Gamma_w'(x)\asymp\Gamma_w'(y)\) uniformly in \(w\) for \(x,y\in E\). As \(\mathcal C_n\) is independent of \(x\), summing over \(w\in\mathcal C_n\) and passing to the limit yields the same comparison for \(p_{\wh A}(x)\) and \(p_{\wh A}(y)\). Since \(\int_E p_{\wh A}\,dm=\widehat{m}(\wh{A})>0\), we obtain \eqref{ind:conditional-lower}.
\end{proof}

\subsection{Maximal return branches}\label{ind:maximal-returns}
We prove parts (1) and (2)
of Proposition~\ref{ind:proposition}.  
A compatible word $w$ is a \emph{return word} if
$\Gamma_w(O)\cap O\ne\varnothing$.

\begin{lemma}\label{ind:return-images}
Every return word satisfies
\begin{equation*}
 \Gamma_w(V_s)\subset V_s,\quad g_w(V_p)\subset V_p,\quad
 \Gamma_w(O)\subset O,\quad\Gamma_w(E)\subset E.
\end{equation*}
If two return words $u,v$ satisfy
$\Gamma_u(O)\cap\Gamma_v(O)\ne\varnothing$, then:
\begin{itemize}
\item if $|u|=|v|$, the inverse branches coincide;
\item if $|u|>|v|$, then
$
 \Gamma_u(O)\subsetneq\Gamma_v(O)$ and $
 \Gamma_u(E)\subset\Gamma_v(E).$
\end{itemize}
\end{lemma}

\begin{proof}
Since $O\subset V_s$, the return condition
$\Gamma_w(O)\cap O\ne\varnothing$ and the niceness property of $V_s$ imply
$\Gamma_w(V_s)\subset V_s$.
By identity $h\Gamma_w=g_wh$, we have
$g_w(h(O))\cap h(O)\ne\varnothing$.
As $h(O)\subset V_p$, niceness of {$V_p$} also gives
$g_w(V_p)\subset V_p$.
Consequently, $\Gamma_w(O)$ is a connected subset of
$
 V_s\cap\mathbb{H}\cap h^{-1}(V_p)
$
that intersects the component $O$, and hence
$\Gamma_w(O)\subset O$.
Moreover, $\Gamma_w$ preserves the nontangential
access condition defining $E$.
Hence $\Gamma_w(E)\subset E$.

Suppose now that \(\Gamma_u(O)\cap\Gamma_v(O)\ne\varnothing\) with \(|u|\ge |v|\). If \(|u|=|v|\), the uniqueness of inverse branches forces \(\Gamma_u=\Gamma_v\). Otherwise, set
\[
 \Gamma_r=B^{|v|}\circ\Gamma_u, \quad
 g_r=f^{|v|}\circ g_u.
\]
These define inverse branches of the remaining iterate \(r\) (with \(|r|=|u|-|v|\)) on \(W_s\) and \(W_p\), respectively. By the conjugacy and the matching identity for \(u\), we have \(h\circ\Gamma_r=g_r\circ h\) on \(O\). Applying \(B^{|v|}\) to the intersecting images then yields \(\Gamma_r(O)\cap O\ne\varnothing\). Thus, \(r\) is a compatible return word. By the first part of the proof, it follows that \(\Gamma_r(O)\subset O\) and \(\Gamma_r(E)\subset E\).

By local inverse uniqueness,
$\Gamma_u=\Gamma_v\circ\Gamma_r$ on a nonempty open subset of $O$.
 Therefore,
$
 \Gamma_u(O)\subset\Gamma_v(O).
$
Taking boundary limits likewise gives
$
 \Gamma_u(E)\subset\Gamma_v(E).
$

Finally, if the two $O$-images were equal at different lengths,
injectivity of $\Gamma_v$ would imply $\Gamma_r(O)=O$, and hence
$B^{|r|}(O)=O$.
This contradicts the boundedness of $O$, since every point of
$\mathbb{H}$ tends to $\infty$ under iteration of $B$.
\end{proof}

Every return branch maps $O$ into $O$.
By Lemma~\ref{pre:shrinking}, the spherical diameter of its image on
$\overline{D_s}$ is arbitrarily small as the iterate time is large enough. The
matching branch has the analogous property on $\overline{D_p}$.
Since $\overline{V_s}\Subset S_0$ and $\overline{V_p}\Subset P_0$,
the images eventually lie in $S_0,P_0$, where spherical and Euclidean
derivatives are uniformly comparable. Thus, there exists
 $N$ such that every return word
of length at least $N$ satisfies, for a fixed $\kappa<1$,
\begin{equation}\label{ind:trapping}
 \Gamma_w(\overline{D_s})\subset S_0,\quad
 g_w(\overline{D_p})\subset P_0,\quad
 \sup_{D_s}|\Gamma_w'|,\ \sup_{D_p}|g_w'|\le\kappa.
\end{equation}
Select those words $w_i$ of length at least $N$ for which no return word $v$ of length
at least $N$ satisfies
$
 \Gamma_{w_i}(O)\subsetneq\Gamma_v(O)
$.
Write $\Gamma_i=\Gamma_{w_i}$, $g_i=g_{w_i}$ and $n_i=|w_i|$, with the index set denoted by $\Lambda$.

\begin{lemma}\label{ind:maximal}
Under the above construction and notations, 
the following  hold.
\begin{enumerate}
\item The sets $\Gamma_i(O)$ (resp. $g_i(h(O))=h(\Gamma_i(O))$) are pairwise disjoint, and the sets $\Gamma_i(E)$ partition $E$ modulo null sets.

\item For every word \(\mathbf{i}=(i_1,\ldots,i_k)\in\Lambda^k\), the compositions
\[
 \Gamma_{\mathbf{i}}=\Gamma_{i_k}\circ\cdots\circ\Gamma_{i_1}
 \quad\text{and}\quad g_{\mathbf{i}}=g_{i_k}\circ\cdots\circ g_{i_1}
\]
map \(D_s\) and \(D_p\) univalently into \(S_0\) and \(P_0\), respectively, with distortion uniformly bounded on $S_0$ and $P_0$ independently of the word .

\item For every nonempty finite  index set $\Xi\subset \Lambda$, the
 limit set $K_\Xi\subset P_0$ of the conformal IFS $\Phi_\Xi=(g_i)_{i\in \Xi}$ lies in $\partial U$.
\end{enumerate}
\end{lemma}

\begin{proof}
(1)
By Lemma~\ref{ind:return-images} and maximality, \(\{\Gamma_i(O)\}_{i\in\Lambda}\) are pairwise disjoint.
The sets \(\Gamma_i(E)\) are also disjoint. Indeed, at any point of \(\Gamma_i(E)\), a sufficiently short Stolz cone lies in \(\Gamma_i(O)\), since \(\Gamma_i^{-1}\) preserves nontangential approach there. A point common to two such sets would thus give a cone in both open images.
The injectivity of \(h\) implies that \(g_i(h(O))=h(\Gamma_i(O))\) are mutually disjoint.

Since the natural extension is conservative and ergodic with \(0<\widehat m(\widehat A_E)<\infty\), almost every backward orbit in \(\widehat A_E\) returns infinitely often. If \(\widehat B^n(\widehat x)\in \widehat A_E\), set \(x=\pi(\widehat x)\) and let \(w\) be the length-\(n\) past prefix of \(\widehat B^n(\widehat x)\). Then \(w\) is compatible, and \(\Gamma_w\) maps \(B^n(x)\in E\) to \(x\in E\). Short cones at the endpoints show that \(w\) is a return word. Thus, for \(n\ge N\), \(x\in \Gamma_w(E)\subset \Gamma_i(E)\) for some \(i\in\Lambda\).

Let \(E_0=E\setminus\bigcup_i\Gamma_i(E)\). The preceding argument yields \(\widehat m(\widehat A_E\cap \pi^{-1}(E_0))=0\). Hence, by Lemma~\ref{erg:natural} and the conditional lower bound in Lemma~\ref{ind:saturation}, the uncovered set \(E_0\) has zero \(m\)-measure.\vspace{2pt}

(2) Property \eqref{ind:trapping} allows arbitrary concatenation of the selected \(\Gamma_i\) and \(g_i\) on the same larger disks \(D_s\) and \(D_p\), where every composition is univalent. By applying Koebe distortion to the entire composition on \(S_0\Subset D_s\) or \(P_0\Subset D_p\), we obtain a bound independent of the word length. \vspace{2pt}

(3) For any finite word \(\mathbf i\), each generator maps \(O\) into itself, so \(h\circ\Gamma_{\mathbf i}=g_{\mathbf i}\circ h\) on \(O\). Moreover, the contraction \(g_{\mathbf i}\) has a unique fixed point \(z_{\mathbf i}\), which is repelling for \(f\). Since iterating \(g_{\mathbf i}\) from \(h(O)\) yields points in \(U\) converging to \(z_{\mathbf i}\), we deduce \(z_{\mathbf i}\in\partial U\). Finally, note that periodic codes are dense in the limit set of a finite conformal IFS, so we prove the last assertion.
\end{proof}

\subsection{Invariant probability and accumulated expansion}
Using the partition from Lemma~\ref{ind:maximal},  define a map \(G:E\to E\) by \(G=B^{n_i}\) on \(\Gamma_i(E)\) for  \(i\in\Lambda\).
The following two lemmas prove parts (3) and (4) of Proposition \ref{ind:proposition}.

\begin{lemma}\label{ind:source-density}
The map $G$ {preserves a probability measure} $\nu=\rho\,m|_E$,
where $\rho>0$ is real analytic on $D_s$.
\end{lemma}
\begin{proof}
Apply the branch operator \eqref{pre:weighted-transfer} to
$\Gamma=(\Gamma_i)_{i\in\Lambda}$. Note that length-$k$ cylinders also partition $E$, so
change of variables and Tonelli's theorem
\cite[Theorem~8.8(a)]{Rudin1987} show that
\[
 \int_E\mathcal L_\Gamma^k\mathbf1\,dm
 =\sum_{|w|=k}m(\Gamma_w(E))=m(E).
\]
Uniform distortion therefore bounds
$\mathcal L_\Gamma^k\mathbf1$ above and away from zero on
$S_0\cap\R$.  By Lemma~\ref{pre:density}, we obtain a positive
real-analytic fixed function $\rho$ of $\LLL_\G$ on $D_s$, normalized by
$\int_E\rho\,dm=1$. {The fixed-point identity
$\LLL_\G(\rho)=\rho$ and the partition of $E$ imply that
$\nu=\rho m|_E$ is a $G$-invariant probability measure.}
\end{proof}

Recall that for $x\in\G_i(E)$, we denote $\tau(x)=n_i$, i.e., $G(x)=B^{\tau(x)}(x)$.

\begin{lemma}\label{ind:accumulated}
The probability $\nu$ satisfies \eqref{ind:reward} and
\eqref{ind:equal-means}.
\end{lemma}

\begin{proof}
Set $Q=a+|b|\in L^1(m)$, and let $N$ be the length threshold in
\eqref{ind:trapping}. For almost every $\widehat x\in \wh{A}_E$, let
$R_N(\widehat x)$ be the time of its $N$-th positive return to
$\wh{A}_E$. This return determines a return word $w$ of length at least
$N$. By the selection rule and Lemma~\ref{ind:return-images},
$\G_w(E)\subset \G_i(E)$ for some $i\in\Lambda$, with $n_i\leq R_N(\wh{x})$.  Hence
\begin{equation}\label{ind:time-comparison}
 \tau(\pi(\widehat x))\le R_N(\widehat x)
 \quad\text{for almost every }\widehat x\in \wh{A}_E.
\end{equation}

By Lemma~\ref{erg:natural}, the natural extension is
conservative and ergodic. Since $0<\widehat m(\widehat A_E)<\infty$,
Lemma~\ref{erg:reward}, applied over $N$ successive excursions,
gives
\begin{equation}\label{ind:kac-excursions}
 \int_{\widehat A_E}\sum_{j=0}^{R_N(\widehat x)-1}
 Q(\pi\circ\widehat B^j(\widehat x))\,d\widehat m(\widehat x)
 =N\int_{\mathbb{R}}Q\,dm<\infty.
\end{equation}
{Disintegrating \eqref{ind:kac-excursions} and using
\eqref{ind:conditional-lower} and \eqref{ind:time-comparison}, we obtain}
\[
 \varepsilon\int_E\sum_{j=0}^{\tau(x)-1}Q(B^jx)\,dm(x)
 \le N\int_{\mathbb{R}}Q\,dm<\infty.
\]
Since $\rho$ is bounded above on $E$, we obtain
\eqref{ind:reward}. The chain rule and boundary semiconjugacy give
$
 \alpha=\sum_{j=0}^{\tau-1}a\circ B^j$ and $
 \beta=\sum_{j=0}^{\tau-1}b\circ B^j,
$
so $\alpha,\beta\in L^1(\nu)$.

Define the lifted measure
\[
 \lambda(Y)=\int_E\sum_{j=0}^{\tau(x)-1}
 \mathbf{1}_Y(B^jx)\,d\nu(x)
\]
for measurable $Y\subset\mathbb{R}$. Then $\lambda\ll m$, and
$G_*\nu=\nu$ implies that $\lambda$ is $B$-invariant. Moreover,
\[
 0<\int_\R a\,d\lambda=\int_E\alpha\,d\nu<\infty.
\]
Since $a>0$  almost everywhere, it follows that
$\lambda$ is $\sigma$-finite. Then uniqueness of the absolutely
continuous invariant $\sigma$-finite measure \cite[Theorem~3.3]{AaronsonOverview} yields
$\lambda=c\,m$ for some $0<c<\infty$. The definition of $\lambda$ implies
\[
 \int_E\tau\,d\nu=\lambda(\mathbb R)=\infty.
\]
Thus the  selected family $\Lambda$ is infinite, and countable as its
branches are indexed by finite words over $\{1,\ldots,d\}$.
By the accumulated-$Q$ bound, we  also obtain $\int|b|\,d\lambda<\infty$.
Therefore
\[
 \int_E\alpha\,d\nu=c\int_{\mathbb{R}}a\,dm,\qquad
 \int_E\beta\,d\nu=c\int_{\mathbb{R}}b\,dm.
\]
These integrals are equal and positive by
\eqref{meas:positive-identity}.
\end{proof}
\begin{proof}[Proof of Proposition \ref{ind:proposition}]
 Lemmas~\ref{int:block} and~\ref{ind:access} supply the set \(E\), the access \(O\), and the compatible branches. Lemmas~\ref{ind:return-images} and~\ref{ind:maximal} establish parts~\eqref{ind:part-branches} and~\eqref{ind:part-geometry}. Lemma~\ref{ind:source-density} yields part~\eqref{ind:part-probability}, while part~\eqref{ind:part-integrals} follows from Lemma \ref{ind:accumulated} .
\end{proof}

\section{Local analytic continuation under dimension one}
\label{sec:pressure}

We adopt the return system of Proposition~\ref{ind:proposition}.
Our aim is the following local rigidity statement.

\begin{proposition}\label{rig:local}
If $\hypdim(\partial U;f)\le1$, then
 the Riemann map $h:\Halfplane\to U$
extends conformally through an open interval of $\Real$.
\end{proposition}

The proof is divided into four steps.
\begin{enumerate}
\item \emph{Upper bounds from dimension.}
The dimension hypothesis bounds the derivative sums: otherwise,
a finite subsystem would generate a hyperbolic set of dimension $>1$
(Lemma~\ref{pr:partition}).

\item \emph{A positive analytic fixed function.}
Equal mean expansion and Jensen's inequality give a positive
lower bound for these sums. Cesàro averaging then produces a
positive real-analytic fixed function \(H\) of \(\mathcal L_g\)
(Lemma~\ref{pr:eigenfunction}).

\item \emph{Matching normalized inverse-branch Jacobians.}
Normalization by \(\rho,H\) and zero relative entropy give
\(p_i=q_i\circ h^*\). Consequently, derivatives of corresponding
inverse words are uniformly comparable
(Proposition~\ref{pr:jacobian}).

\item \emph{Local analytic continuation.}
The real-analytic functions \(q_i\) and \(q_i\circ g_w\) either
determine \(h^*\) locally or lead to analytic curves or a linear
expanding repeller. Boundary regularity and inverse-branch
rescaling handle the curve case; Ji--Xie rigidity excludes the
linear case (Proposition~\ref{rig:local}).
\end{enumerate}

This mechanism follows Mauldin--Przytycki--Urba\'nski
\cite{MPU2001}. Their rigidity theorems assume a homeomorphism of
limit sets and equivalence of conformal measures. Here, however, $h^*$ is
initially only measurable and may identify different accesses, so
the boundary identification and rescaling argument remain essential.

For a word $w=(i_1,\ldots,i_k)\in\Lambda^k$ of selected return branches, write
\[
 \Gamma_w=\Gamma_{i_k}\circ\cdots\circ\Gamma_{i_1},\quad
 g_w=g_{i_k}\circ\cdots\circ g_{i_1},\quad
 N_w=\sum_{j=1}^k n_{i_j}.
\]
The first letter acts first. Thus $|w|=k$ counts returns, whereas
$N_w$ is the original iterate time.
For \(x\in E\) with a full itinerary, define its forward \(n\)-\emph{itinerary} by
\begin{equation}\label{eq:10}
 \iota_n(x)=(i_n,\ldots,i_1)\quad\text{with}\quad
 G^{j-1}(x)\in\Gamma_{i_j}(E),\ j=1,\ldots,n.
\end{equation}
It follows that $\Gamma_{\iota_n(x)}(G^n(x))=x$.

We take both extrema of \(|\Gamma_w'|\) on \(\overline{S_0}\) and both extrema of \(|g_w'|\) on \(\overline{P_0}\).
Recall that $d\nu=\rho\,dx$ is a probability on $E$, with $\rho>0$
real analytic on $D_s$, and $h^*(E)\subset V_p\Subset P_0$.
The common extension disks give a word-independent Koebe bound and
constants $C>0$, $0<\kappa<1$ such that
\begin{equation}\label{eq:word-contraction}
 \sup_{D_p}|g_w'|+\sup_{D_s}|\Gamma_w'|\le C\kappa^{|w|}.
\end{equation}
Matching on the access domain and its boundary gives, for every word,
\begin{equation}\label{rig:matching}
 h\Gamma_w=g_wh\quad\text{on }O,\qquad \Gamma_w(O)\subset O,
 \qquad h(O)\subset P_0,
\end{equation}
\begin{equation}\label{eq:4}
 h^*\circ\Gamma_w(x)=g_w\circ h^*(x),\quad\text{for a.e. }x\in E.
\end{equation}
The open sets $g_i(h(O))$ are pairwise disjoint, and we use this
open-set condition when selecting branches of a common iterate.

\subsection{Dimension bounds the derivative sums}

\begin{lemma}[Selecting branches of a common iterate]
\label{pr:common-iterate}
Let $\mathcal W\subset\Lambda^k$ be finite and suppose
$\sum_{w\in\mathcal W}r_w^s>1$, where
$r_w=\inf|g_w'|$ and $s>0$. There are integers $\ell,N\ge1$ and
a family $\mathcal V$ of concatenations of $\ell$ words from
$\mathcal W$, all with $N_v=N$, such that $(g_v)_{v\in\mathcal V}$
is a disjoint-type IFS and $\sum_{v\in\mathcal V}(\inf|g_v'|)^s>1$.
Its limit set $K\subset\partial U$ is a conformal expanding repeller
for $f^N$, and $X=\bigcup_{j=0}^{N-1}f^j(K)$ is a hyperbolic set
of $f$. In particular,
$\hypdim(\partial U;f)\ge\dimH X\ge\dimH K\ge s$.
\end{lemma}
\begin{proof}
Write $S=\sum_{w\in\mathcal W}r_w^s>1$ and
$N_*=\max_{w\in\mathcal W}N_w$, and choose $\ell$ with
$S^\ell>\ell N_*$. For $1\le M\le\ell N_*$, let
\[
 \mathcal V_M=\{v=w_1\cdots w_\ell:
 w_j\in\mathcal W,\ N_v=M\}.
\]
The sum of all product weights $\prod_jr_{w_j}^s$ is $S^\ell$, so
one class $\mathcal V_N$ has weight at least $S^\ell/(\ell N_*)$.
Set $\mathcal V=\mathcal V_N$. Note that
$\inf|g_v'|\ge\prod_jr_{w_j}$. Hence
\[
 \sum_{v\in\mathcal V}(\inf|g_v'|)^s
 \ge S^\ell/(\ell N_*)>1.
\]

All words in $\mathcal V$ have return length $k\ell$, so the sets
$g_v(h(O))$ are pairwise disjoint and the branches are distinct.
Moreover, since $f^N\circ g_v=\operatorname{id}$ on $D_p$ for every
$v\in\mathcal V$, any intersection of $g_u(D_p)$ and
$g_v(D_p)$ would give $g_u=g_v$ by inverse uniqueness.
Therefore $(g_v)_{v\in\VVV}$ forms a disjoint-type conformal IFS.

Only finitely many original return symbols occur. By
Lemma~\ref{ind:maximal}(3), their limit set $K$ lies in
$\partial U$, with $\dimH K\ge s$ by Lemma~\ref{pre:orbit-completion}. Note that its expanding map agrees with $f^N$ near $K$.
Since \(f(\partial U)=\partial U\), the  argument in Lemma~\ref{pre:iterate}  shows that \(X\subset \partial U\) is hyperbolic for \(f\). The remaining conclusions follow.
\end{proof}

\begin{lemma}\label{pr:partition}
If $\hypdim(\partial U;f)\le1$, there is a constant $K_0$ such that
\begin{equation}\label{eq:partition-bound}
 \sum_{w\in\Lambda^k}\inf|g_w'|\le1\quad\text{and}\quad
 Z_k:=\sum_{w\in\Lambda^k}\sup|g_w'|\le K_0,\quad\forall\,k\ge1.
\end{equation}
\end{lemma}
\begin{proof}
If the first sum exceeds one, a finite subfamily $\mathcal W$
satisfies
\[
 \sum_{w\in\mathcal W}(\inf|g_w'|)^s>1
\]
for some $s>1$ sufficiently close to one. Then Lemma~\ref{pr:common-iterate}
contradicts the dimension hypothesis. The second inequality follows
from the common Koebe bound $\sup|g_w'|\le K_0\inf|g_w'|$.
\end{proof}

\subsection{An analytic fixed function in the original coordinate}

\begin{lemma}\label{pr:eigenfunction}
If $\hypdim(\partial U;f)\le1$, the operator $\mathcal L_g$
associated to $g=(g_i)_{i\in\Lambda}$ by \eqref{pre:weighted-transfer} has a strictly
positive real-analytic fixed function $H$ on $D_p$.
\end{lemma}
\begin{proof}
By Lemma~\ref{pre:density}, it is enough to check that, for some $z_0\in P_0$,
\begin{equation}\label{eq:physical-transfer-bound}
 0<c\le\mathcal L_g^k\mathbf1(z_0)\le C'<\infty,
 \quad\forall\ k\ge0.
\end{equation}

Recall $\psi=\alpha-\beta\in L^1(\nu)$ and
$\int_E\psi\,d\nu=0$ from Proposition~\ref{ind:proposition}(4). For every $k\geq1$,
set $S_k\psi=\sum_{j=0}^{k-1}\psi\circ G^j$.
On the partition $E=\bigsqcup_{|w|=k}\Gamma_w(E)$ modulo null sets,
the chain rule and matching identification \eqref{eq:4} give
$$e^{S_k\psi(\Gamma_wx)}=|g_w'(h^*(x))|/\Gamma_w'(x).$$
By changing variables on each member and using Tonelli, we obtain
\begin{equation*}
 \int_Ee^{S_k\psi}\,d\nu
 =\int_E\sum_{|w|=k}\rho(\Gamma_wx)
       |g_w'(h^*(x))|\,dx.
\end{equation*}
Since \(G\) preserves the probability measure \(\nu\), we have \(\int_E S_k\psi\,d\nu=0\). Hence, Jensen's inequality gives
$1\le \int_Ee^{S_k\psi}\,d\nu.
$
For a fixed \(z_0\in P_0\), Koebe distortion, the boundedness of \(\rho\), and the derivative sum bound \eqref{eq:partition-bound} together yield
\[
1\le \int_Ee^{S_k\psi}\,d\nu
 \le C\sum_{|w|=k}|g_w'(z_0)|\le CK_0.
\]
Note that \(\mathcal{L}_g^k\mathbf{1}(z_0)=\sum_{|w|=k}|g_w'(z_0)|\) by \eqref{pre:branch-iterate}, then estimate \eqref{eq:physical-transfer-bound} holds.
\end{proof}


\subsection{Equality of the inverse-branch Jacobians}

Assume henceforth that $\hypdim(\partial U;f)\le1$. For each $k\geq 1$ and every word $w\in\Lambda^k$,
define
\begin{equation}\label{eq:5}
 p_w(x)=\frac{\rho(\Gamma_wx)|\Gamma_w'(x)|}{\rho(x)},\qquad
 q_w(z)=\frac{H(g_wz)|g_w'(z)|}{H(z)}.
\end{equation}
Following the fixed-point identities for $\rho,H$, we obtain
$\sum_{|w|=k}p_w=\sum_{|w|=k}q_w=1$.
These functions are real analytic on $D_s,D_p$, respectively.
For a Borel set $A\subset E$, the change-of-variables formula gives
\[
 \nu(\Gamma_i(A))=\int_A p_i\,d\nu.
\]
Thus $p_i$ is the Jacobian of $\Gamma_i$ with respect to $\nu$.
We call $q_i$ the corresponding inverse-branch Jacobian in the original
coordinate: it is the local stretching factor of $g_i$ for the conformal
length element $H(z)|dz|$. 

\begin{proposition}\label{pr:jacobian}
For almost every $x\in E$, simultaneously for all words $w$,
\begin{equation}\label{eq:jacobian-equality}
 p_w(x)=q_w(h^*(x)).
\end{equation}
Consequently there are word-independent constants $c_1,C_1>0$ with
\begin{equation}\label{eq:derivative-comparison}
 c_1\le\frac{|g_w'(h^*(x))|}{\Gamma_w'(x)}\le C_1
 \quad\text{for a.e. }x\in E.
\end{equation}
\end{proposition}
\begin{proof}
The function $v=\log\rho-\log H\circ h^*$ is bounded on $E$. For each $i\in\Lambda$, matching property \eqref{eq:4} and the definition of $\psi$ show that
\begin{equation}\label{eq:log-probability-ratio}
 \log\frac{p_i(x)}{q_i(h^*(x))}
 =v(\Gamma_ix)-v(x)-\psi(\Gamma_ix).
\end{equation}
The partition $E=\sqcup_i \G_i(E)$ and change of variables give, first for nonnegative
and then for integrable $\varphi$,
\begin{equation}\label{eq:backward-probability-formula}
 \int_E\sum_ip_i(x)\varphi(\Gamma_ix)\,d\nu(x)
 =\int_E\varphi\,d\nu.
\end{equation}
In particular,
\[
 \int_E\sum_ip_i
 \left|\log\frac{p_i}{q_i\circ h^*}\right|\,d\nu
 \le2\|v\|_\infty+\int_E|\psi|\,d\nu<\infty.
\]
Thus we may integrate \eqref{eq:log-probability-ratio} term by term.
The $v$ terms cancel by \eqref{eq:backward-probability-formula}. So
\begin{equation}\label{eq:relative-entropy}
 \int_E\sum_ip_i\log\frac{p_i}{q_i\circ h^*}\,d\nu
 =-\int_E\psi\,d\nu=0.
\end{equation}

For almost every $x$, set $t_i=q_i(h^*(x))/p_i(x)$. Since both
families sum to one and the logarithmic sum converges absolutely,
\[
 \sum_ip_i\log(1/t_i)
 =\sum_ip_i(t_i-1-\log t_i)\ge0.
\]
Each summand on the right is nonnegative and vanishes only at
$t_i=1$. Equation~\eqref{eq:relative-entropy} therefore proves
\eqref{eq:jacobian-equality} for individual branches.

On a common conull set invariant under \(G\) and the \(\Gamma_i\), multiplication along a word cancels the intermediate densities, thereby proving the identity for every \(w\). 

Finally, the identification \eqref{eq:jacobian-equality} yields
\[
 \frac{\Gamma_w'(x)}{|g_w'(h^*(x))|}
 =\frac{\rho(x)}{\rho(\Gamma_wx)}
  \frac{H(g_w(h^*(x)))}{H(h^*(x))}.
\]
So \eqref{eq:derivative-comparison} follows from the positive upper and lower bounds for $\rho,H$ on
$\overline{S_0},\overline{P_0}$.
\end{proof}

\begin{lemma}\label{rig:nonconstant}
At least one function $q_i$ with $i\in\Lambda$ in \eqref{eq:5} is nonconstant.
\end{lemma}
\begin{proof}
If $q_i\equiv c_i$ for every $i$, it then follows that
\begin{equation}\label{eq:9}
H(g_wz)|g_w'(z)|=c_wH(z)
\end{equation}
for every word $w$, where $c_w$ is the product of the
letter constants. 

We claim that two generators in $(g_i)_{i\in\Lambda}$ have
distinct fixed points. Otherwise, all generators, and hence all
their finite compositions, fix the same point. The shrinking
images along almost every itinerary would then force $h^*$ to
equal this point almost everywhere on $E$, contradicting boundary
uniqueness.

Let $r$ and $s$ be the respective original times of these two
generators. For sufficiently large $\ell$, their $s\ell$-th and
$r\ell$-th powers give inverse branches $u,v$ of $f^N$, where
$N=rs\ell$, with disjoint compact images in $P_0$. Their limit
set $K\subset\partial U$ is an infinite expanding repeller for
$f^N$, conjugate to the full shift on two symbols.

Set $V(z)=-\log H(z)-\log(1+|z|^2)$. For $g_w\in\{u,v\}$ and
$y\in g_w(K)$, following equation~\eqref{eq:9} and the spherical derivative formula,
\[
 \log(f^N)^\#(y)=V(f^N(y))-V(y)-\log c_w.
\]
The function $V$ is continuous on $K$, and the last term is constant
on each of the disjoint sets $u(K),v(K)$, hence locally constant on
$K$. This implies that $K$ is a linear repeller,
contradicting
Theorem~\ref{pre:linear-rigidity} as $f^N$ has parabolic
fixed points.
\end{proof}

\subsection{Local analytic continuation}
\label{rig:section}
We first prove a special case.

\begin{lemma}\label{rig:rescaling}
If $h$ has a finite nonzero angular derivative on a positive-measure
subset of $E$, then it extends holomorphically through an open
interval of $\Real$.
\end{lemma}

\begin{proof}
Select \(x_0\) in the intersection of the positive-measure set where \(h\) has a finite nonzero angular derivative and a \(G\)-invariant conull set on which \eqref{eq:derivative-comparison} and the boundary matching identities hold. Set \(b_0=h^*(x_0)\), \(a=h'(x_0)\ne0\) (as angular derivative). Set \(x_n=G^n(x_0)\), \(y_n=h^*(x_n)\), and let \(\iota_n(x_0)\) be the \(n\)-itinerary of \(x_0\), see \eqref{eq:10}. Define \(\Gamma_n=\Gamma_{\iota_n(x_0)}\) and \(g_n=g_{\iota_n(x_0)}\). Then we have \(\Gamma_n(x_n)=x_0\) and \(g_n(y_n)=b_0\). Since \(s_n=\Gamma_n'(x_n)>0\) tends to zero, estimate \eqref{eq:derivative-comparison} gives
\begin{equation}\label{rig:scale}
 |g_n'(y_n)|\asymp s_n.
\end{equation}
Passing to a subsequence, we may assume \(x_n\rightarrow x_*\) and \(y_n\rightarrow y_*\).

Define the normalized maps
\[
 S_n(z)=\frac{\Gamma_n(z)-x_0}{s_n},
 \qquad
 R_n(w)=\frac{g_n(w)-b_0}{s_n}.
\]
Koebe distortion and \eqref{rig:scale} imply that these families are locally bounded on \(D_s\) and \(D_p\), respectively. Moreover,
\[
 S_n(x_n)=R_n(y_n)=0,\qquad
 S_n'(x_n)=1,\qquad |R_n'(y_n)|\asymp1.
\]
After passing to a further subsequence, they converge locally uniformly to nonconstant univalent maps \(S\) and \(R\), with \(S(x_*)=R(y_*)=0\) and \(S'(x_*)=1\).

By real symmetry, $S_n(D_s\cap\mathbb H)\subset\mathbb H$.
The nonconstant limit $S$ therefore has positive imaginary part
there. For any compact set $K\subset O$, since $S_n$ uniform convergence on $K$,
it follows that $\inf_K\operatorname{Im}S_n>0$ uniformly for large $n$.
Together with local boundedness, we obtain
\[
 |\Gamma_n(z)-x_0|=O_K(s_n),
 \quad
 \operatorname{Im}\Gamma_n(z)\asymp_K s_n,
 \quad z\in K.
\]
Hence \(\Gamma_n(z)\) approaches \(x_0\) nontangentially, uniformly on \(K\). The angular derivative at \(x_0\) therefore yields
\[
 \frac{h(\Gamma_n(z))-b_0}{s_n}
 =aS_n(z)+o(1)
\]
uniformly on \(K\). By \eqref{rig:matching}, the left-hand side equals \(R_n(h(z))\), so
\begin{equation}\label{rig:limit-identity}
 R(h(z))=aS(z),\quad z\in O.
\end{equation}

Since \(R\) is univalent on \(D_p\) and \(aS(x_*)=R(y_*)=0\), there is a disk \(D\Subset D_s\) centered at \(x_*\) such that \(aS(D)\subset R(D_p)\). Thus \(R^{-1}\circ(aS)\) is holomorphic on \(D\). Since \(x_n\in E\subset\overline O\), we have \(x_*\in\overline O\), so \(D\cap O\ne\varnothing\). Equation~\eqref{rig:limit-identity} identifies \(R^{-1}\circ(aS)\) with \(h\) on this nonempty open set. The identity theorem on \(D\cap\mathbb H\) now gives a holomorphic extension through \(D\cap\mathbb R\).
\end{proof}

\begin{proof}[Proof of Proposition~\ref{rig:local}]
 By
 Lemma~\ref{rig:nonconstant}, we can choose  $i_0\in\Lambda$ such that $q=q_{i_0}$ is non-constant, and denote $p=p_{i_0}$.
For $z=s+it$, gradients below mean real gradients
$\nabla q=(q_s,q_t)$. Define
\[
 D_w=\det\bigl(\nabla q,\nabla(q\circ g_w)\bigr).
\]
Take a common conull set $E_0\subset E$, invariant under $G$ and all
$\Gamma_i$, on which the itineraries  and all matching and Jacobian
identities hold. Thus for every $x\in E_0$,
\begin{equation}\label{rig:profiles}
 q(h^*(x))=p(x)\quad\text{and}\quad
 q(g_w(h^*(x)))=p(\Gamma_wx).
\end{equation}
These are identities between real-valued functions. Although $h^*$ is initially only measurable, the right-hand sides
are real analytic in the real variable $x$.\vspace{2pt}

(1) \emph{Independent observations.}
Suppose $D_w(h^*(x_0))\ne0$ for some word $w$ and $x_0\in E_0$.
The real-analytic inverse function theorem gives a neighborhood
$V$ of $b_0=h^*(x_0)$ on which $Q=(q,q\circ g_w)$ is a
diffeomorphism onto an open subset of $\Real^2$.
At $x_0$, the pair $(p(x_0),p(\Gamma_wx_0))$ equals $Q(b_0)$.
Thus, on a sufficiently small real interval $I\ni x_0$,
\[
 \eta(x)=(Q|_V)^{-1}\bigl(p(x),p(\Gamma_wx)\bigr)
\]
is defined and real analytic. Its real power series gives a holomorphic extension after shrinking \(I\).

We identify this extension with $h$ using the return cylinders. Denote $w_n=\iota_n(x_0)$ the $n$-itinerary of $x_0$, and 
set $C_n=\Gamma_{w_n}(E_0)$. Since $\Gamma_{w_n}$ is a real
diffeomorphism, $C_n$ has positive measure. It contains $x_0$
because $x_0=\Gamma_{w_n}(G^nx_0)$ and $G^n(x_0)\in E_0$.
Moreover, boundary matching \eqref{eq:4} places both $h^*(C_n)$ and $b_0$ in
$g_{w_n}(P_0)$, while $C_n$ and $x_0$ lie in
$\Gamma_{w_n}(S_0)$. By equation~\eqref{eq:word-contraction},
\[
 \sup_{x\in C_n}\bigl(|x-x_0|+|h^*(x)-b_0|\bigr)\rightarrow0,\quad\text{as }n\to\infty.
\]
Thus $C_n\subset I$ and $h^*(C_n)\subset V$ for large $n$.
Applying the single inverse $(Q|_V)^{-1}$ to
\eqref{rig:profiles}, we have $h^*=\eta$ on $C_n$.
Thus  $h$ coincides with $\eta$ in the
upper half-neighborhood by
Lusin--Privalov uniqueness
\cite[Section~6.1, p.~126]{Pommerenke1992}.\vspace{2pt}

(2) \emph{An analytic zero set.}
If the first case does not occur, then $D_w\circ h^*=0$ on $E_0$
for every word $w$. Suppose that $D_w\not\equiv0$ for some $w$.
By Lemma~\ref{pre:zero-sets}, its zero set is covered by countably
many rectifiable analytic arcs and countably many points.
By Lemma~\ref{pre:local-log}, the preimage under $h^*$ of each
point has measure zero.
Hence, since
$m(E_0)>0$, there exists one such arc $\gamma$ such that
\[
 m\{x\in E_0:h^*(x)\in\gamma\}>0.
\]
Lemmas~\ref{pre:rectifiable} and \ref{rig:rescaling} then imply
that $h$ extends holomorphically through a nonempty open interval
of $\mathbb{R}$.\vspace{2pt}

(3) \emph{A common level-line field.}
It remains to treat the case
\begin{equation}\label{rig:rank-one}
 D_w\equiv0\quad\text{for every word }w.
\end{equation}
On the regular set
$
 \mathcal R=\{z\in P_0:\nabla q(z)\ne0\}
$,
let $\ell_z=(\nabla q(z))^\perp$ be the unoriented tangent line
to the level curve of $q$. By \eqref{rig:rank-one}, the gradients
of $q$ and $q\circ g_w$ are parallel. The chain rule therefore
gives
\begin{equation}\label{rig:line-invariance}
 g_w'(z)\ell_z=\ell_{g_w(z)},
 \quad\text{whenever }z,g_w(z)\in\mathcal R.
\end{equation}

Suppose first that every word has its fixed point in the critical
set of $q$. For $x\in E_0$, as shown in Case (1), the fixed point of
$g_{\iota_n(x)}$ and $h^*(x)$ lie in the same shrinking image.
Thus the fixed points converge to $h^*(x)$, and
$\nabla q(h^*(x))=0$. Since $q$ is nonconstant, its critical set
lies in the zero set of a nonzero real-analytic partial derivative.
A similar zero-set argument as in Case (2) then yields a holomorphic
continuation of $h$.

Otherwise, for some word $w_0$, $g=g_{w_0}$ fixes a point $b\in\mathcal R$. By
\eqref{rig:line-invariance}, its multiplier
$\lambda=g'(b)$ is real, and $0<|\lambda|<1$. Let $\vartheta$ be
a local Koenigs coordinate of $g$ near $b$.
A standard argument extends it univalently to $P_0$.
Normalize $\vartheta$ so that
$\vartheta(b)=0$ and $\vartheta'(b)\ell_b=\mathbb{R}$.

The transformed line field
${\widetilde\ell_{\vartheta(z)}=\vartheta'(z)\ell_z}$ satisfies
\[
 \widetilde\ell_{\lambda\zeta}
 =\lambda\widetilde\ell_\zeta
 =\widetilde\ell_\zeta
\]
near zero.  Iterating this
identity and using continuity of the line field at zero, we obtain 
$
 \widetilde\ell_\zeta=\widetilde\ell_{\lambda^n\zeta}
 \longrightarrow\widetilde\ell_0=\mathbb{R}.
$
Thus $\widetilde\ell_\zeta=\mathbb{R}$ near $0$.
Writing
$\widetilde q=q\circ\vartheta^{-1}$ and $\zeta=\xi+i\eta$, it follows that
$
\partial\widetilde q/\partial\xi=0$
near zero. Real-analyticity extends this identity throughout the
connected domain $\Omega=\vartheta(P_0)$. Hence all regular level
lines of $\widetilde q$ are horizontal.

For each $i\in \Lambda$, the set $\mathcal R\cap g_i^{-1}(\mathcal R)$ is
open and dense. On its image under $\vartheta$,
\eqref{rig:line-invariance} shows that the derivative of
$\widetilde g_i=\vartheta\circ g_i\circ\vartheta^{-1}$ is real-valued.
The open mapping and identity theorems therefore imply
\[
 \widetilde g_i(\zeta)=a_i\zeta+b_i
 \quad(\zeta\in\Omega),
 \ a_i\in\mathbb{R}\setminus\{0\},\ b_i\in\mathbb{C}.
\]
Then the two-branch construction in the proof of
Lemma~\ref{rig:nonconstant}  produces an infinite
linear conformal expanding repeller for an iterate $f^N$,
contradicting Theorem~\ref{pre:linear-rigidity}.

Thus $h$ continues holomorphically in every case. Since $h$ is
nonconstant,  shrinking the
interval gives a conformal continuation.
\end{proof}

\section{Smooth Julia set}
\label{sec:global}

 We complete the proof of Theorem~\ref{thm:parabolic} with the following continuation lemma.

\begin{lemma}\label{rig:all-circle}
Let $U$ be an {$f$-invariant} simply connected attracting or parabolic domain. Let $\phi:\D\to U$ be a Riemann map, so that $g=\phi^{-1}\circ f\circ \phi$ is the restriction of a finite \Bla.
If $\phi$ extends meromorphically through a nonempty open arc of
$\mathbb S$, then $\phi$ extends to
a rational map $R:\overline{\mathbb C}\to\overline{\mathbb C}$ with degree at most $2$, such that, after a Möbius conjugacy, $J(f)=\partial U$ is a  circle
if $\deg R=1$, and is a line segment if
$\deg R=2$.
\end{lemma}

Brolin essentially proved this lemma for attracting basins \cite[Lemma~9.1]{Brolin1965}. We will adapt his argument to the present setting in Appendix~B.

\begin{proof}[Proof of Theorem~\ref{thm:parabolic}]
If this dimension is at most $1$, Proposition~\ref{rig:local} gives a conformal extension of $h$ across an open
real interval. Applying Lemma~\ref{rig:all-circle}, we obtain
$\partial U=J(f)$ and the circle or segment alternative.
\end{proof}

\appendix

\section{A direct common-radius argument for rational maps}\label{app:radius}

Here we give a direct proof of Proposition \ref{pro:jove}
without using Jové's theorem.

Recall the chordal metric $\chi$ in Section~2.1. 
Set
\[
  \mathcal V_f=\{0\}\cup f(\operatorname{Crit}(f)),\qquad
  r_f(y)=\tfrac14\min\{1,\chi(y,\mathcal V_f)\},
\]
Fix a $y\notin\mathcal V_f$. The disk $D_\#(y,r_f(y))$  contains no critical value of $f$. For each $z\in f^{-1}(y)$, let $\iota_{f,z}$ be the inverse branch of $f$ on this disk with $\iota_{f,z}(y)=z$. If $y$ is near the parabolic point $0$, we have $$r_f(y)=\chi(y,0)/4\asymp |y|.$$ 
By Lemma~\ref{pre:local-log}, \(\mathcal V_f\cup f^{-1}(\mathcal V_f)\) is \(\mu_\infty\)-null. Each coordinate of the natural extension has marginal \(\mu_\infty\), so almost every backward orbit avoids this set in every coordinate. We restrict to these orbits below.

For $0<\varepsilon\le1/2$, denote
\[
  M_\varepsilon(z)=
   \sup_{0<\chi(\xi,f(z))<\varepsilon r_f(f(z))}
    \frac{\chi(\iota_{f,z}(\xi),z)}{\chi(\xi,f(z))}
  \quad\text{and}\quad
  L_\varepsilon(z)=\frac{r_f(f(z))}{r_f(z)}M_\varepsilon(z).
\]
Then for every $w\in D_{\#}(f(z), \varepsilon r_f(f(z)))$,
\begin{equation}\label{eq:app-hopf-radius}
  \frac{\chi(\iota_{f,z}(w),z)}{r_f(z)}
  \le L_\varepsilon(z)\frac{\chi(w,f(z))}{r_f(f(z))}.
\end{equation}

\begin{lemma}\label{lem:app-hopf-step}
For $0<\varepsilon\le1/2$ we have $\log L_\varepsilon\in L^1(\mu_\infty)$,
and
\[
  \lim_{\varepsilon\downarrow0}\int\log L_\varepsilon\,d\mu_\infty
  =-\int\log f^\#\,d\mu_\infty<0.
\]
\end{lemma}

We can give a quick proof of Proposition \ref{pro:jove} using this lemma.

\begin{proof}[Proof of Proposition \ref{pro:jove} under Lemma \ref{lem:app-hopf-step}]
Fix \(\varepsilon\) such that \(\int\log L_\varepsilon\,d\mu_\infty<0\). By Lemma~\ref{pre:boole}, the restriction \(f|_{\partial U}\) is conservative and ergodic with respect to \(\mu_\infty\). By Lemma~\ref{erg:natural}, its natural extension \((\widehat{\partial U},\widehat f,\widehat\mu_\infty)\) shares these properties.

The function $r_f^q$ is positive almost everywhere and $r_f^q(y)\asymp|y|^q$ near $0$. Then it belongs to $L^1(\mu_\infty)$ by Lemma~4.4. We can apply Hopf-Stepanov ergodic theorem \cite[Theorem~4.2]{AaronsonOverview}  to the inverse shift $\wh{f}^{-1}$ and obtain that, for $\widehat\mu_\infty$-almost every $\widehat z$,
\[
  \frac{\sum_{j=1}^n\log L_\varepsilon(z_{-j})}
       {\sum_{j=1}^n r_f^q(z_{-j})}
  \longrightarrow
  \frac{\int\log L_\varepsilon\,d\mu_\infty}
       {\int r_f^q\,d\mu_\infty}<0.
\]
Coupled with the fact that the denominator tends to \(+\infty\) by conservativity, we deduce that   $\prod_{j=1}^n L_\varepsilon(z_{-j})\to0$ as $n\to\infty$. Thus, we can choose a number $C(\widehat z)\ge1$ bounding these products for all $n$. Set $r_{\widehat z}=\varepsilon r_f(z_0)/(2C(\widehat z))$.

Given any $w_0\in D_\#(z_0,r_{\widehat z})$, set $w_j=\iota_{f,z_{-j}}(w_{j-1})$ whenever defined. Successively using  \eqref{eq:app-hopf-radius} gives
\[
  \frac{\chi(w_n,z_{-n})}{r_f(z_{-n})}
  \le \left(\prod_{j=1}^n L_\varepsilon(z_{-j})\right)
       \frac{\chi(w_0,z_0)}{r_f(z_0)}
  <\frac{\varepsilon}{2}
  \qquad (n\ge0),
\]
Thus $w_n$ lies in the disk on which the next inverse branch $\iota_{f,z_{-n-1}}$ is well-defined. For every $n\ge1$, the composition $\iota_{f,z_{-n}}\circ\cdots\circ\iota_{f,z_{-1}}$ is univalent on the same disk $D_\#(z_0,r_{\widehat z})$. It sends $z_0$ to $z_{-n}$ and is a right inverse of $f^n$ there.
\end{proof}

It remains to prove Lemma \ref{lem:app-hopf-step}.

\begin{proof}[Proof of Lemma \ref{lem:app-hopf-step}]
Write $\ell_f=\log r_f$ and $\Delta_f=\ell_f\circ f-\ell_f$. Then $\log L_\varepsilon=\Delta_f+\log M_\varepsilon$. We first prove the integrability of both terms, uniform in $\varepsilon$.

Near \(0\), the normal form \eqref{pre:normal1} gives \(\chi(f(z),z)=O(|z|^{q+1})\). Consequently, \(\chi(f(z),0)/\chi(z,0)=1+O(|z|^q)\), which yields \(\Delta_f(z)=O(|z|^q)\). Let \(\iota_f\) be the inverse germ of \(f\) fixing \(0\), satisfying \(\iota_f(w)=w-a_{q+1}w^{q+1}+O(w^{q+2})\). For \(z\) sufficiently close to \(0\), the local inverse branch \(\iota_{f,z}(w)\) coincides with \(\iota_f(w)\) on \(D_\#(f(z),r_f(f(z)))\) for all \(w\) with \(|w|\le C|z|\). For any \(w\ne f(z)\) in this disk, integrating \(\iota_f'\) along the straight segment from \(f(z)\) to \(w\) yields
\[
  \frac{|\iota_f(w)-z|}{|w-f(z)|}=1+O(|z|^q).
\]
Since \(\iota_f(u)=u+O(|u|^{q+1})\), replacing the two Euclidean distances by chordal distances only multiplies the quotient by \(1+O(|z|^{q+2})\). Hence, \(\log M_\varepsilon(z)=O(|z|^q)\) uniformly in \(\varepsilon\).

Away from $0$, $\Delta_f$ has at most finite logarithmic singularities at
$\mathcal V_f\cup f^{-1}(\mathcal V_f)$. For $w$ with $0<\chi(w,f(z))\le\varepsilon r_f(f(z))$, the shortest spherical arc from $f(z)$ to $w$ stays within $D_\#(f(z), r_f(f(z))/2)$. Integrating $\iota_{f,z}^\#$ along this arc and comparing chordal and spherical geodesic distances gives the upper bound in
\[
  \frac{1}{f^\#(z)}\le M_\varepsilon(z)
  \le C\sup_{\chi(w,f(z))\le r_f(f(z))/2}\iota_{f,z}^\#(w).
\]
The lower bound follows by letting $w$ tend to $f(z)$ in the definition of $M_{\varepsilon}(z)$. If $c\in f^{-1}(\mathcal V_f)$, $c\ne0$, and $e=f(c)$, then for $z$ near $c$ we have $\chi(w,e)\asymp\chi(f(z),e)$ on the disk in the upper bound. Denote $m=\deg(f|_c)$. Then
\[
  \iota_{f,z}^\#(w)\asymp\chi(f(z),e)^{1/m-1}
  \asymp\chi(z,c)^{1-m}.
\]
For $z$ outside the chosen neighborhoods of $f^{-1}(\mathcal V_f)$,
the distance $\chi(f(z),\mathcal V_f)$ is bounded below by a positive
constant. For every $w\in D_\#(f(z), r_f(f(z))/2)$, 
\[
  \chi(w,\mathcal V_f)\ge
  \chi(f(z),\mathcal V_f)-\frac{1}{2} r_f(f(z))
  \ge \frac{7}{8}\chi(f(z),\mathcal V_f).
\]
Consequently, the points \(\iota_{f,z}(w)\) lie in a compact set disjoint from \(\operatorname{Crit}(f)\), so \(\iota_{f,z}^\#(w)=1/f^\#(\iota_{f,z}(w))\) is uniformly bounded for such \(z\) and \(w\). Furthermore, \(f^\#\) is bounded on the sphere. Combining these bounds with Lemma \ref{lem:meas:general},  we obtain that $\Delta_f$ and $\log M_\varepsilon$ both belong to $L^1(\mu_\infty)\).

For every large integer $N$, denote $\ell_{f,N}=\max\{\ell_f+N,0\}$. This bounded function vanishes near $0$, and is therefore integrable by Lemma~4.4. Invariance gives $\int(\ell_{f,N}\circ f-\ell_{f,N})\,d\mu_\infty=0$. These differences converge to $\Delta_f$ and are bounded in modulus by $|\Delta_f|$, so $\int\Delta_f\,d\mu_\infty=0$. By the definition of the spherical derivative, $M_\varepsilon(z)\to\iota_{f,z}^\#(f(z))=1/f^\#(z)$ as $\varepsilon\downarrow0$. Then the asserted identity and its sign follows from dominated convergence and Proposition \ref{meas:identity}.
\end{proof}

\section{The proof of Lemma \ref{rig:all-circle}}\label{sec:11}
We adapt the outline in the proof of \cite[Lemma~9.1]{Brolin1965}. In both cases
$J(g)=\mathbb S$, and $g$ has no critical points on $\mathbb S$.
Let $I$ be the given extension arc. By
topological exactness, some iterate satisfies
$g^n(I)\supset\mathbb S$.  Local inverse branches therefore extend $\phi$ across the
entire circle by the identity $\phi=f^n\circ\phi\circ\beta$.
The extensions agree on $\D$, so $\phi$ is meromorphic on
$D_r=\{|z|<r\}$ for some $r>1$.

If $U$ is attracting, the continuation argument in the proof of
\cite[Lemma~9.1]{Brolin1965} now gives a rational extension of $\phi$.
We next construct the rational extension in the parabolic case.
By Proposition~\ref{pro:model}, the interior
and exterior disks are parabolic basins of the same fixed point
$p\in\mathbb S$.

Choose a small  disk $V$ with $p\in V$ and  $\overline{V}\subset D_r$, and set
$\Omega=\overline{\mathbb C}\setminus \overline{V}$. For sufficiently large
$n$,
\[
 g^n(\overline{\mathbb C}\setminus D_r)\subset\operatorname{int}V,
 \qquad
 (g^n)^{-1}(\Omega)\subset D_r.
\]
Thus $f^n\circ\phi$ is meromorphic on $(g^n)^{-1}(\Omega)$.
Since $(g^n)^{-1}(\mathbb D)=\mathbb D$, the semiconjugacy shows
that it is constant on each fiber over $\Omega\cap\mathbb D$.
Along a path in \(\Omega\) avoiding the critical values, continue all inverse branches simultaneously. The meromorphic functions obtained by composing them with \(f^n\circ\phi\) agree initially, and hence agree along the entire path. Continuation around a loop merely permutes these equal function germs. Thus, \(f^n\circ\phi\) descends to a single-valued meromorphic function away from the critical values. Near a critical point, the local normal form of \(g^n\) is \(t\mapsto t^m\). Constancy on its fibers implies that the Laurent expansion of \(f^n\circ\phi\) contains only powers \(t^{mj}\), so the descended function is also meromorphic at the critical value.

On the connected overlap $\Omega\cap D_r$, the descended
function agrees with $\phi$ by the identity theorem. They
therefore glue to a meromorphic function $R$ on
$\overline{\mathbb C}$, which is rational. The identity theorem
then extends the original semiconjugacy to
\[
 f\circ R=R\circ g
 \qquad\text{on }\overline{\mathbb C}.
\]

The continuity of $R$ and conformality of $R|_{\Disk}$ give
$R(\mathbb S)=\partial U$. In both cases, the iterates of $g$ converge
locally uniformly to a constant on each complementary disk of
$\mathbb S$. Since
$f^n\circ R=R\circ g^n$ and $R$ is a finite branched covering,
this convergence descends locally to the image of each component.
Thus $R(\overline{\mathbb C}\setminus\mathbb S)\subset F(f)$, and
\[
 J(f)\subset R(\mathbb S)=\partial U\subset J(f).
\]
For a regular value $b\in J(f)$, every one of its $\deg R$
preimages therefore lies on $\mathbb S$.
The images of their disk-side neighborhoods are disjoint, since
$R|_{\Disk}$ is injective, and each occupies a tangent angle of $\pi$
at $b$. There can be at most two such sides, so $\deg R\le2$.

If \(\deg(R)=1\), the image is a generalized circle. If \(\deg(R)=2\), the nontrivial M\"obius deck involution of \(R\) preserves \(\mathbb{S}\) and exchanges its complementary disks---again by injectivity on \(\Disk\). Its two fixed points lie on \(\mathbb{S}\). After a M\"obius conjugate, we may assume that the involution is \(z\mapsto-z\). Thus, \(R(z)=T(z^2)\) for some M\"obius map \(T\). Consequently, \(J(f)=T([0,\infty])\) is a closed generalized-circle arc.

\end{document}